\documentclass[11pt,reqno]{amsart}
\usepackage{graphicx}
\usepackage{color}
\usepackage{amsmath,amssymb,amsthm,amsfonts}
\allowdisplaybreaks[2]
\usepackage{graphicx}
\usepackage{color}
\usepackage{multicol}
\usepackage[pagewise]{lineno}
\usepackage{enumitem}
\usepackage{hyperref} 
\hypersetup{
    colorlinks=true,
    linkcolor=blue,
    citecolor=red,
    urlcolor=blue
}
\usepackage[a4paper, textwidth=17cm, textheight=22.5cm, centering]{geometry}

\makeatletter

\newcommand{\Rmnum}[1]{\expandafter\@slowromancap\romannumeral #1@}
\makeatother

\newtheorem{thm}{Theorem}[section]

\newtheorem{lemma}[thm]{Lemma}
\newtheorem{remark}{Remark}[section]
\newtheorem{theorem}[thm]{Theorem}

\newtheorem{corollary}[thm]{Corollary}

\usepackage[numbers,sort&compress]{natbib}
\usepackage{setspace}
\usepackage{ragged2e}
\justifying  
\makeatletter
\renewcommand{\l@section}{\@tocline{1}{0em}{0em}{0pt}{\bfseries}}
\renewcommand{\l@subsection}{\@tocline{2}{0em}{2.8em}{0pt}{}}
\makeatother
\usepackage{mathrsfs}
\makeatletter
\renewcommand{\@settitle}{%
  \begin{center}
    \baselineskip14pt\relax
    \bfseries
    \@title
  \end{center}
}
\makeatother
\usepackage{etoolbox}
\patchcmd{\section}{\scshape}{\upshape\bfseries}{}{}
\makeatletter
\patchcmd{\@seccntformat}{\protect\@secnumfont}{}{}{}
\patchcmd{\@setauthors}
  {\MakeUppercase{\authors}}
  {\authors}
  {}{}
\makeatother
\makeatletter
\patchcmd{\@maketitle}
  {\global\topskip42\p@\relax}
  {\global\topskip10\p@\relax}
  {}{}
\makeatother

\makeatletter
\patchcmd{\@maketitle}
  {\dimen@34\p@ \advance\dimen@-\baselineskip}
  {\dimen@0\p@}
  {}{\PackageError{manuscript}{Title spacing patch failed}{}}
\makeatother
\AtBeginEnvironment{thebibliography}{\interlinepenalty=10000\relax}

\begin{document}
\numberwithin{equation}{section}
\title[Global spherically symmetric classical solutions]{Global existence of spherically symmetric classical solutions to the 3D compressible viscoelastic equations with large initial data in an exterior domain}
\author{Yifeng Huang}
\address{
	School of Mathematics, South China University of Technology,
	Guangzhou, 510641, China} \email{mahyf@mail.scut.edu.cn}	

\author{Qingqing Liu}
\address{
	School of Mathematics, South China University of Technology,
	Guangzhou, 510641, China} \email{maqqliu@scut.edu.cn}

\author{Changjiang Zhu*}
\address{
	School of Mathematics, South China University of Technology,
	Guangzhou, 510641, China} \email{machjzhu@scut.edu.cn}

\thanks{$^*$Corresponding author: Changjiang Zhu}
\begin{abstract}
In this paper, we study the 3D compressible viscoelastic equations in an exterior domain. For large, spherically symmetric initial data satisfying certain structural condition, with the initial density bounded above and away from zero, we prove the global existence and uniqueness of a spherically symmetric classical solution. We derive the spherically symmetric formulation of the system and reveal the intrinsic structural identities underlying the radial and tangential deformations. Exploiting these structures, we prove that both the density and the deformation components remain strictly positive and bounded on any finite time interval.
\vspace{2ex}

\bigbreak \noindent \textbf{{AMS subject classifications (2020):}} 35Q35; 76A10; 76N10.
\end{abstract}
\maketitle
    \section{Introduction}
    \subsection{Background and related results}
    In this paper, we consider the 3D compressible viscoelastic fluid model, which is governed by the following system (see \cite{Qian_Zhang,Zhu}):
    \begin{equation}
        \label{3D_equation}
        \left\{\begin{array}{l}
            \partial_{t}\rho+\nabla \cdot\left(\rho  \mathbf{u}\right)=0,   \\
            \displaystyle	\rho \left(\partial_{t}\mathbf{u}+ \mathbf{u} \cdot\nabla
            \mathbf u\right)
            +\nabla P\left(\rho \right)-\mu \Delta\mathbf u
            -\left(\mu + \lambda\right)\nabla  \nabla \cdot \mathbf u
            =\nabla \cdot \left(\frac{\mathbf F \mathbf F^{T}}{\det\mathbf F}\right),   \\[1mm]
            \partial_{t} \mathbf F+\mathbf u\cdot \nabla \mathbf F=\nabla \mathbf u \mathbf F,
        \end{array}\right.
    \end{equation}
    where $\rho$ denotes the density, $\mathbf{u}$ denotes the 3D velocity field, and $\mathbf{F}$ denotes the $3 \times 3$ deformation tensor. The pressure satisfies
    $$P(\rho)=a \rho^{\gamma}, \qquad a>0, ~~~ \gamma>1,$$
    and the viscosity coefficients $\mu$ and $\lambda$ satisfy the physical constraints
    $\mu>0$ and $2\mu+3\lambda\geq 0$.
    The notation $\nabla \cdot \left(\frac{\mathbf F \mathbf F^{T}}{\det\mathbf F}\right)$ represents the vector $\left\{\partial_j\left(\frac{F_{ik} F_{jk}}{\det \mathbf{F}}\right)\right\}_{3\times 1}$, and $\nabla \mathbf u \mathbf F$ represents the matrix $\left\{\partial_k u_i F_{kj}\right\}_{3\times 3}$. For convenience, the Einstein summation convention over repeated lowercase Latin indices is adopted throughout.

    System \eqref{3D_equation} extends the compressible Navier--Stokes equations by incorporating deformation-tensor evolution and the resulting elastic stress. In recent years, this system has attracted considerable attention from mathematical researchers. In \cite{Hu_Wang2}, Hu and Wang first established the local well-posedness of the Cauchy problem. Subsequently, Hu, Wang in \cite{Hu_Wang} and Qian, Zhang in \cite{Qian_Zhang} independently obtained global existence of solutions in critical Besov spaces for initial data near the constant equilibrium state. Since then, the global well-posedness of this system for small perturbations of the constant equilibrium state has been further investigated; we refer to
    \cite{Bai_Zhang, Han_Zi, Hu_Wu, Huang_Liu_Zhu, Ish, Ish2, Liu_Meng_Wu_Zhang, Pan_Xu, Zhu} and the references therein. In particular, Fu, Huang and Jiang in \cite{Fu_Huang_Jiang} and Zhao, Zou in \cite{Zhao_Zou} studied the global well-posedness of compressible viscoelastic systems when the elasticity coefficient is sufficiently large relative to the initial data. However, their results still do not allow arbitrarily large initial data.

    To investigate global well-posedness for arbitrarily large initial data, the authors of the present paper first studied the one-dimensional compressible viscoelastic fluid in \cite{Huang_Liu_Zhu2}, establishing the global existence and large-time behavior of classical solutions under large initial perturbations around a non-constant steady state. A natural question is whether this result can be extended to higher dimensions. In the one-dimensional case, the deformation tensor degenerates into a scalar, which substantially reduces the complexity of the problem. In genuinely multi-dimensional problems, however, the deformation tensor is a multi-dimensional matrix with highly intricate coupling among its components.
    As a first step in this direction, we consider the global existence of classical solutions with large initial data under a spherically symmetric reduction in this paper. In this setting, the deformation tensor decomposes into a radial component and a tangential component, so we still must handle the coupling between two deformation components. The spherically symmetric reduction simplifies the problem while preserving the multi-component nature of the deformation tensor.

    The global well-posedness with large spherically symmetric initial data
    has been extensively studied for the multi-dimensional compressible Navier--Stokes equations. In \cite{Nikolaev}, Nikolaev established the global existence of classical solutions to the initial-boundary value problem in a bounded annular domain, under the assumption that the initial density and temperature are strictly positive. Later, Fujita-Yashima and Benabidallah in \cite{Yashima, Yashima2} extended this result to non-negative initial density and temperature. Notably, the proofs in \cite{Nikolaev, Yashima, Yashima2} depend heavily on the boundedness of the annular domain.
    To overcome this restriction, Jiang in \cite{Jiang} constructed a sequence of approximate problems on bounded domains and derived \textit{a priori} estimates uniform in the outer radius, thereby proving the global existence of classical solutions with large spherically symmetric initial data in 2D and 3D exterior domains and establishing the large-time behavior of the velocity field in 3D. Moreover, Nakamura et al. in \cite{Nakamura1, Nakamura2} investigated the asymptotic stability of stationary solutions under large initial perturbations in both isentropic and non-isentropic case with spherically symmetric external forces in exterior domains. When thermal radiation is taken into account, related well-posedness results for multi-dimensional spherically symmetric classical solutions with large initial data can be found in \cite{Wan_Wu, Wei_Zhang_Zhu, Zhu2}.

    \subsection{Spherical symmetry reduction and main theorem}
    To avoid the singularity at the origin, for a given $r_1>0$, we consider the exterior domain
    $\Omega_{r_1}:=\left\{\left. x\in \mathbb{R}^3 \right| \ |x|> r_1\right\}$.
    On the space-time domain $\Omega_{r_1}\times (0, T)$, we supplement system \eqref{3D_equation} with the spherically symmetric initial data
    \begin{equation}
        \label{3D_Initial_condition}
        \begin{aligned}[b]
            &\rho(x, 0)=\rho_0(r),  \quad \mathbf{u}(x, 0)=u_0(r) \frac{x}{r},
            \quad \mathbf{F}(x, 0)=f_0(r) \frac{x \otimes x}{r^2} + g_0(r) \left(\mathbf{I} - \frac{x \otimes x}{r^2}\right),
        \end{aligned}
    \end{equation}
    where $r=|x|$,
    together with the no-slip boundary condition on the inner boundary:
    \begin{equation}
        \label{3D_Boundary_condition}
        u(r_1, t)=0,  \quad t\in(0, T).
    \end{equation}
    For any $T>0$, we will prove that when the initial data satisfy appropriate regularity and structural conditions, the above initial-boundary value problem admits a unique spherically symmetric classical solution on $\Omega_{r_1}\times (0, T)$ of the form:
    \begin{itemize}
        \setlength{\itemsep}{6pt}
        \item density: $\rho=\rho(r, t)$,
        \item velocity field: $\mathbf{u}= u(r, t) \frac{x}{r}$,
        \item deformation tensor: $\mathbf{F} = f(r, t) \frac{x \, \otimes \, x}{r^2} + g(r, t) \left(\mathbf{I} - \frac{x \, \otimes \, x}{r^2}\right)$.
    \end{itemize}
    Here $f$ and $g$ denote the radial and tangential deformation components respectively, and $x \otimes x$ denotes the matrix $xx^{T}=\left\{x_i x_j\right\}_{3\times 3}$.

    The above spherically symmetric form for the deformation tensor $\mathbf{F}$ is inspired by the work of Chen and Tu in \cite{Chen_Tu} on the compressible Oldroyd-B model. In \cite{Chen_Tu}, to match the term $\eta \mathbf{I}$ appearing in the equation for $\mathbf{T}$, they wrote the Cauchy stress tensor $\mathbf{T}$ in the form
    $$\mathbf{T}=\tau(r,t)\frac{x  \otimes  x}{r^2}+\pi(r,t) \mathbf{I}.$$
    In the present paper, since $\det \mathbf{F}=fg^2$, both deformation components must be considered to ensure the non-degeneracy of $\mathbf{F}$.

    Next, we reduce system \eqref{3D_equation} to its 3D spherically symmetric form. Computing the elastic stress tensor under spherical symmetry yields
    \begin{equation}
        \label{Symmetric_elastic_stress}
        \begin{aligned}[b]
           \partial_j\left(\frac{F_{ik} F_{jk}}{\det \mathbf{F}}\right)=&\,
            \partial_j \left[f^{-1}g^{-2}\left(f\frac{x_i x_k}{r^2}+g\left( \delta_{ik}-\frac{x_i x_k}{r^2}\right)\right)
            \left(f\frac{x_k x_j}{r^2}+g\left( \delta_{kj}-\frac{x_k x_j}{r^2}\right)\right)\right]
            \\[1mm]=&\,\partial_j\left[f^{-1}g^{-2}\left(f^2\frac{x_i x_j}{r^2}+g^2\left( \delta_{ij}-\frac{x_i x_j}{r^2}\right)\right)\right]
            \\[1mm]=&-f^{-2}\partial_i f+\frac{x_i x_j}{r^2}\partial_j\left(fg^{-2}-f^{-1}\right)+\left(fg^{-2}-f^{-1}\right)\partial_j\left(\frac{x_ix_j}{r^2}\right)
            \\[1mm]=&\,\frac{x_i x_j}{r^2}\partial_j\left(fg^{-2}\right)+\frac{2x_i}{r^2}\left(fg^{-2}-f^{-1}\right)
            \\[1mm]=&\,\frac{x_i}{r}\left[\partial_r \left(fg^{-2}\right)+\frac{2}{r}\left(fg^{-2}-f^{-1}\right)\right],
        \end{aligned}
    \end{equation}
    where we have used the orthogonality of $\frac{x \otimes x}{r^2}$ and $\mathbf{I}-\frac{x \otimes x}{r^2}$. For the unit vector $\frac{x}{r}$, the radial derivative of each component vanishes, namely,
    $$\partial_r \left(\frac{x_i}{r}\right)=-\frac{x_i}{r^2}+\frac{1}{r}\partial_r x_i=-\frac{x_i}{r^2}+\frac{x_j}{r^2}\delta_{ij}=0.$$
    Substituting the spherically symmetric form of $\mathbf{F}$ and $\mathbf{u}$ into $\eqref{3D_equation}_3$ gives
    \begin{equation}
        \label{Symmetric_deformation}
        \begin{aligned}[b]
            &\frac{x_i x_j}{r^2}\left(\partial_t f+u\partial_r f\right)+\left(\delta_{ij}-\frac{x_i x_j}{r^2}\right)\left(\partial_t g+u\partial_r g\right)
            \\[1mm]=&\,\partial_k \left(u \frac{x_i}{r}\right)\left[f\frac{x_k x_j}{r^2}
            +g\left(\delta_{kj}-\frac{x_k x_j}{r^2}\right)\right]
            \\[1mm]=&\left(\partial_k u \frac{x_i}{r}+\frac{u}{r}\delta_{ik}-\frac{u}{r}\frac{x_i x_k}{r^2}\right)\left[f\frac{x_k x_j}{r^2}
            +g\left(\delta_{kj}-\frac{x_k x_j}{r^2}\right)\right]
            \\[1mm]=&\,\frac{x_i x_j}{r^2}f \partial_r u+\left(\delta_{ij}-\frac{x_i x_j}{r^2}\right)\frac{u}{r}g.
        \end{aligned}
    \end{equation}
    Rearranging \eqref{Symmetric_deformation} yields
    $$\left(\partial_t f +u \partial_r f-f\partial_r u\right)\frac{x \otimes x}{r^2}
    +\left(\partial_t g+u \partial_r g-gur^{-1}\right)\left(\mathbf{I}-\frac{x \otimes x}{r^2}\right)=0.$$
    By the orthogonality of the two projection matrices, we obtain the separate evolution equations for $f$ and $g$. In summary, similarly to the Navier--Stokes equations, \eqref{3D_equation} reduces to the following 3D spherically symmetric system:
    \begin{equation}
        \label{Symmetric_equation}
        \left\{\begin{array}{l}
            \partial_t \rho +\partial_r \left(\rho u\right)+2r^{-1}\rho u=0,  \\
            \rho\partial_t  u+\rho u\partial_r u+\partial_r \left(a\rho^{\gamma}-fg^{-2}\right)-2r^{-1}\left(fg^{-2}-f^{-1}\right)-\nu \partial_r\left[r^{-2}\partial_r \left(r^2 u\right)\right]=0,  \\
            \partial_t f+u \partial_r f-f \partial_r u=0,  \\
            \partial_t g+u\partial_r g-g ur^{-1}=0,
        \end{array}\right.
    \end{equation}
    where $\nu=2\mu+\lambda$. The initial condition is
    \begin{equation}
        \label{Symmetric_initial}
        (\rho, u, f, g)(r, 0)=(\rho_0, u_0, f_0, g_0)(r)\to (1, 0, 1, 1), \quad r\to \infty,
    \end{equation}
    and the boundary condition is
    \begin{equation}
        \label{Symmetric_boundary}
        u(r_1, t)=0,  \quad t\in(0, T).
    \end{equation}

    To prove the global existence of classical solutions, it is more convenient to study \eqref{Symmetric_equation} in Lagrangian coordinates.
    Define the Lagrangian mass coordinates $(\xi, \tau)$ by
    $$
        \xi = \int_{r_1}^{r} \rho(s,  t) s^2 \,\mathrm{d}s,  \quad \tau=t.
    $$
    Let the specific volume be $v = 1/\rho$, then
    $$
        \partial_\xi = vr^{-2} \partial_r,  \quad \partial_\tau = \partial_t + u \partial_r.
    $$
    By convention, we still denote $(\xi, \tau)$ by $(x, t)$. Thus, system \eqref{Symmetric_equation} becomes
    \begin{equation}
        \label{Main_eq}
        \left\{\begin{aligned}
            &\partial_t v=\partial_x \left(r^2 u\right),
            \\&\partial_t u=r^2 \partial_x \left[\nu v^{-1}\partial_x\left(r^2 u\right)-av^{-\gamma}+fg^{-2}\right]+2vr^{-1}\left(fg^{-2}-f^{-1}\right),
            \\&\partial_t f=f v^{-1}r^2\partial_x u,
            \\&\partial_t g=g ur^{-1}.
        \end{aligned}\right.
    \end{equation}
    For notational simplicity, we retain $(\rho_0, u_0, f_0, g_0)$ to denote the transformed initial data, so that
    \begin{equation}
        \label{Initial_condition}
            (v, u, f, g)(x, 0)=(v_0, u_0, f_0, g_0)(x)\to (1, 0, 1, 1), \quad  x\to \infty,
    \end{equation}
    where $v_0=1/\rho_0$, and the boundary condition is
    \begin{equation}
        \label{Boundary_condition}
            u(0, t)=0, \quad t\in(0, T).
    \end{equation}
    The Eulerian radial coordinate $r$ is determined by
    \begin{equation}
        \label{eq_r}
        r^3(x, t)=r_1^3+3\int_0^x v(y, t)\,  \mathrm{d}y,
    \end{equation}
    and satisfies
    \begin{equation}
        \label{Dt_r}
        \partial_t r(x,t)=r(x,t)^{-2}\int_0^x v_t(y,t)\,\mathrm{d}y=u(x,t)-r(x,t)^{-2}r_1^2u(0,t)=u(x,t).
    \end{equation}

    In Appendix \ref{Sec_Appendix}, we investigate the intrinsic structures satisfied by the radial deformation $f$ and tangential deformation $g$ for both system \eqref{Main_eq} in Lagrangian coordinates and system \eqref{Symmetric_equation} in Eulerian coordinates. In fact, these structures are the spherically symmetric manifestation of the structural identities satisfied by the density and deformation tensor in the 3D system:
    \begin{equation}
        \label{3D_structure}
        \rho \det \mathbf{F}=1, \qquad F_{lk}\partial_{x_{l}}F_{ij}-F_{lj}\partial_{x_{l}}F_{ik} = 0, \quad i,j,k=1,2,3.
    \end{equation}
    We derive their connection in Eulerian coordinates in Lemma \ref{Structure_source_lemma}.
    By Lemmas \ref{La_structure_lemma} and \ref{La_structure_lemma2}, if the initial data satisfy
    \begin{equation}
        \label{In_structure}
        f_0 g_0^2=v_0, \quad g_0(x)=g_0(0)\left[\frac{\left(r_1^3+3\int_0^x v_0(y)\,\mathrm{d}y\right)}{r_1^3+3g_0(0)^3x}\right]^{\frac{1}{3}},
    \end{equation}
    then throughout the evolution of the system it holds identically that
    \begin{equation}
        \label{Structure}
        f(x,t) g(x,t)^2=v(x,t), \quad g(x, t)=g_0(0)\left[\frac{\left(r_1^3+3\int_0^x v(y, t)\,\mathrm{d}y\right)}{r_1^3+3g_0(0)^3x}\right]^{\frac{1}{3}}.
    \end{equation}
    Thus, spherical symmetry reduces the coupled multi-component constraints of the higher-dimensional system to explicit scalar relations: for a fixed $g_0(0)$, once the specific volume $v$ is given, the tangential deformation $g$ is determined by an integral relation, and the radial deformation $f$ follows from the algebraic relation $f=vg^{-2}$.

    The main result of this paper is stated as follows.
    \begin{theorem}
        \label{Main_theorem}
        Let $r_1, a, \nu>0$, $\gamma>1$, and $\alpha\in(0,1)$.
        Suppose the initial data $(v_0,u_0,f_0,g_0)$ satisfy the structural condition \eqref{In_structure} as well as
        $$
        \begin{aligned}
            &0<K_1\le v_0\le K_2<\infty,\qquad g_0(0)>0,\\
            &v_0-1,\ u_0,\ r_0^2\partial_xv_0,\ r_0^2\partial_xu_0,\
            r_0^4\partial_x^2u_0\in L^2(\mathbb R^+),\\
            &v_0\in C_{\rm loc}^{1+\alpha}([0,\infty)),\qquad
            u_0\in C_{\rm loc}^{2+\alpha}([0,\infty)),
        \end{aligned}
        $$
        where
        $$
        r_0^3(x)=r_1^3+3\int_0^x v_0(y)\,\mathrm dy.
        $$
        Assume further that the initial data satisfy the boundary compatibility conditions $u_0(0)=0$ and
        $$
        \left[
            \nu r_0^2\partial_x\!\left(v_0^{-1}\partial_x(r_0^2u_0)\right)
            +r_0^2\bigl(a\gamma v_0^{-\gamma-1}+g_0^{-4}\bigr)\partial_xv_0
            -\frac{2}{r_0}(f_0-g_0)^2
        \right]_{x=0}=0.
        $$
        Then the problem \eqref{Main_eq}--\eqref{Boundary_condition} admits a unique global classical solution $(v,u,f,g)$, and the structural relations \eqref{Structure} hold for all time.
        For any $T>0$, we have
        $$
        v,f,\partial_tv\in C_{\rm loc}^{1+\alpha,\frac{1+\alpha}{2}}([0,\infty)\times[0,T]),
        \qquad
        u,g\in C_{\rm loc}^{2+\alpha,1+\frac{\alpha}{2}}([0,\infty)\times[0,T]),
        $$
        and
        $$
        v-1,\ u,\ f-1,\ g-1,\ r^2v_x,\ r^2u_x,\ r^4u_{xx},\
        v_t,\ u_t\in L^\infty(0,T;L^2(\mathbb R^+)),
        $$
        while the far-field condition holds uniformly on $[0,T]$, i.e.,
        $$
        \lim_{x\to\infty}\sup_{0\leq t\leq T}|(v-1,u,f-1,g-1)(x,t)|=0.
        $$
        Moreover, there exist positive constants $\underline{v}$, $\overline{v}$, $\underline{f}$, $\overline{f}$, $\underline{g}$, and $\overline{g}$, depending on $T$, such that
        $$\underline{v}\leq v\leq \overline{v}, \quad \underline{f}\leq f\leq \overline{f}, \quad \underline{g}\leq g\leq \overline{g}.$$
    \end{theorem}

    Theorem \ref{Main_theorem} establishes the global existence and uniqueness of spherically symmetric classical solutions to the Lagrangian system \eqref{Main_eq} under large initial perturbations, assuming strictly positive upper and lower bounds on the initial density. Our approach largely follows the method introduced by Jiang \cite{Jiang}: we first construct approximate problems on bounded intervals $x\in (0,K)$ ($K\in \mathbb{Z}^{+}$), derive \textit{a priori} estimates uniform in $K$, and then pass to the limit $K \to \infty$ to obtain a solution on $x\in (0,\infty)$.

    \subsection{Main difficulties and proof strategy}
        This paper addresses the global well-posedness of spherically symmetric compressible viscoelastic fluids with large initial data in an exterior domain. In contrast to the spherically symmetric Navier--Stokes equations, the presence of elastic stress induces a coupling between radial and tangential deformations, and the core challenge is to handle this coupling.
        Specifically, the main difficulties and innovations of this paper are summarized as follows.

        \begin{enumerate}[
            label=$\bullet$,
            leftmargin=0em,
            labelsep=0.6em,
            itemsep=0.5em,
            topsep=0.3em]

            \item \textbf{Structural identities and boundary compatibility of the approximate initial data.}
            Motivated by the deformation structure of the multi-dimensional system, we establish the structural relations \eqref{Structure}, which play a crucial role in decoupling the radial and tangential deformations. Since the initial structural condition \eqref{In_structure} requires $g_0$ to depend nonlocally on $v_0$, a direct local cut-off of the original initial data would violate \eqref{In_structure}. Therefore, unlike \cite{Jiang}, we construct the approximate initial specific volume by introducing an additional nonlocal correction $\lambda_K$ to fit this nonlocal coupling, and define the approximate initial deformation components by the structural condition; see Section \ref{Sec_approx} for details. Such approximate initial data satisfy both \eqref{In_structure} and the boundary compatibility conditions, which is essential for the solvability of the approximate problems.

            \item \textbf{Indefinite potential energy and structural compensation.}
            In the basic energy estimate, the total potential energy density is given by
            $$
            \Phi(f,g)=\frac{a}{\gamma-1}(fg^2)^{1-\gamma}+(a-1)fg^2+\frac12 f^2+g^2-\frac{(2a+1)\gamma-1}{2(\gamma-1)}.
            $$
            When $0<a<1$, the term $(a-1)fg^2$ makes $\Phi$ indefinite for large deformations. Inspired by Hu's idea in \cite{Hu} of modifying the energy estimate via divergence-type structural constraints, we use the structural relations \eqref{Structure} to construct a total-derivative compensation term:
            $$
            \Psi(f,g)=fg^2-f-2g+2=\partial_x\left(\frac{1}{3} r^3-r^3g^{-2}+\frac{1}{2} r^3g^{-3}+\frac{1}{2} x\right).
            $$
            Then, $\widetilde{\Phi}(f,g)=\Phi(f,g)+\Psi(f,g)$ controls the deformation perturbations for all $f,g>0$ and every $a>0$, yielding $L^2$ bounds for $f-1$ and $g-1$ independent of any pointwise bounds on $v, f, g$.

            \item \textbf{Pointwise estimates for the specific volume and deformation components.}
            Unlike the Navier--Stokes equations, preventing degeneracy in our system requires positive upper and lower bounds not only for the specific volume but also for the deformation components. To avoid circular reasoning, we derive these bounds sequentially. First, we use the basic $L^2$ estimates and the nonlocal expression for $g$ to obtain a pointwise positive lower bound for $g$. Next, we average the effective viscous flux over unit intervals, control the average of the source term $fg^{-2}$ using the positive lower bound of $g$ and the local $L^2$ bound of $f$, and derive a first-order linear differential inequality for $v^{\gamma}$. This yields upper bounds for $v$ and $g$. However, when the same method is applied to the lower bound for $v$, the average of $v^{-\gamma}$ no longer has the favorable sign, and the local integrability from the basic energy is insufficient to control it. Instead, we establish a local derivative estimate for $v$ and apply the Newton--Leibniz formula to obtain a positive lower bound for $v$. Finally, the upper and lower bounds for $f$ follow directly from those for $v$ and $g$.

        \end{enumerate}

        The remainder of the paper is organized as follows. In Section \ref{Sec_approx}, we construct the approximate problems on the bounded interval $(0,K)$. In Section \ref{Sec_approx_estimate}, we establish \textit{a priori} estimates for the approximate solutions uniformly with respect to $K$. In Section \ref{Sec_proof}, we pass to the limit of the approximate solutions to construct the solution on $\mathbb{R}^{+}\times (0,T)$. In Appendix \ref{Sec_Appendix}, we prove the structural identities of the radial deformation $f$ and tangential deformation $g$.
        
        \vspace{4mm}

        \textbf{Notation:} Throughout this paper, we use the abbreviation
        $\|\cdot\|:=\|\cdot\|_{L^2\left(\mathbb{R}^{+}\right)}$. For any $\alpha \in (0,1)$, we define the local H\"older space
        $$
            C_{\rm{loc}}^{k+\alpha,\frac{k+\alpha}{2}}\left([0,\infty)\times [0,T]\right):=\bigcap_{R>0}C^{k+\alpha,\frac{k+\alpha}{2}}\left([0,R]\times [0,T]\right).
        $$
        For a function $z_K$ defined on $(0,K)$ and a function $z$ defined on $(0,\infty)$, we say that $z_K$ converges to $z$ in $L^2$ if
        $$\left\|z_K-z\right\|_{L^2(0,K)}+\left\|z\right\|_{L^2(K,\infty)}\to 0.$$
        When no confusion arises, $C$ denotes a generic positive constant independent of $T$ and $K$, and $C(T)$ denotes a positive constant depending on $T$ but independent of $K$. These constants may vary from line to line.

    \section{The approximate problem}
    \label{Sec_approx}
    In this section, we construct the approximate problem on the bounded interval $[0,K]$.
    First, we construct the approximate initial data $(v_K^0, u_K^0, f_K^0, g_K^0)$. For any sufficiently large $K\in \mathbb{Z}^+$, let $\phi_K$ be a smooth cut-off function on $\mathbb{R}$ satisfying
    $$\phi_K(x)=1, \ x\in [0,K/2]; \quad \phi_K(x)=0, \ x \geq K,$$
    and
    \begin{equation}
        \label{Cut_off}
        0\leq \phi_K(x)\leq 1, \quad |\phi_K^{(i)}(x)|\leq C_{i}K^{-i}, \quad i=1, 2,
    \end{equation}
    where $C_{i}$ are independent of $K$. To ensure that the approximate initial data satisfy the compatibility condition at the right boundary $x=K$, we define
    $$\lambda_K:=\frac{g_0(0)^3\left(r_1^3+3\int_0^K v_0(y)\phi_K(y)\,\mathrm{d}y\right)}{r_1^3+3g_0(0)^3\int_0^K\phi_K(y)\,\mathrm{d}y},$$
    and set the approximate initial data as
    \begin{equation}
        \label{Approx_data}
        \begin{aligned}
            u_K^0(x)=&\,u_0(x)\phi_K(x), \quad v_K^0(x)=v_0(x)\phi_K(x)+\lambda_K\left[1-\phi_K(x)\right],
            \\r_K^0(x)=&\left(r_1^3+3\int_0^xv_K^0(y)\,\mathrm{d}y\right)^{\frac{1}{3}}, \quad g_K^0(x)=g_0(0)\left(\frac{r_1^3+3\int_0^x v_K^0(y)\,\mathrm{d}y}{r_1^3+3g_0(0)^3x}\right)^{\frac{1}{3}},
            \\[1mm] f_K^0(x)=&\left(g_K^{0}(x)\right)^{-2}v_K^0(x).
        \end{aligned}
    \end{equation}
    By the definitions above, at the right boundary $x=K$ we have
    $$v_K^0(K)=\lambda_K, \quad \partial_x v_K^0(K)=0, \quad u_K^0(K)=\partial_x u_K^0(K)=\partial_x^2u_K^0(K)=0.$$
    From the definitions of $\lambda_K$, $g_K^0$, and $v_K^0$, it follows that
    $$
    \begin{aligned}
    \left[g_K^0(K)\right]^3=&\,g_0(0)^3\frac{r_1^3+3\int_0^K v_0(y)\phi_K(y)\,\mathrm{d}y+3\lambda_K K-3\lambda_K\int_0^K\phi_K(y)\,\mathrm{d}y}{r_1^3+3g_0(0)^3K}
    \\[1mm]=&\,g_0(0)^3\frac{r_1^3+3\lambda_K K}{r_1^3+3g_0(0)^3K}+r_1^3\frac{\lambda_K-g_0(0)^3}{r_1^3+3g_0(0)^3K}=\lambda_K=v_K^0(K),
    \end{aligned}
    $$
    and hence
    $$f_K^0(K)=g_K^0(K)=\lambda_K^{\frac{1}{3}}, \quad \partial_x g_K^0(K)=\partial_x f_K^0(K)=0.$$
    Using these relations, we can verify the compatibility of the approximate initial data at the right boundary:
    \begin{equation}
        \label{Compatibility}
        \begin{aligned}[b]
           0=&\left.\left(r_K^0\right)^2 \partial_x \left[\nu \left(v_K^0\right)^{-1}\partial_x\left(\left(r_K^0\right)^2 u_K^0\right)-a\left(v_K^0\right)^{-\gamma}+f_K^0\left(g_K^0\right)^{-2}\right]\right|_{x=K}
           \\[1mm]&+\left.2v_K^0\left(r_K^0\right)^{-1}\left[f_K^0\left(g_K^0\right)^{-2}-\left(f_K^0\right)^{-1}\right]\right|_{x=K}.
        \end{aligned}
    \end{equation}
    The compatibility at the left boundary is inherited from the original initial data.
    In addition, the approximate initial data enjoy the following properties.
    \begin{lemma}
        \label{Initial_approx}
        Under the assumptions of Theorem \ref{Main_theorem}, for any $K\in \mathbb{Z}^{+}$, we have
        $$
        \begin{aligned}
            \min\left\{g_0(0)^3, K_1\right\}\leq&\,  v_K^0\leq \max\left\{g_0(0)^3, K_2\right\},
            \\[1mm] \min\left\{g_0(0), K_1^{\frac{1}{3}}\right\}\leq&\, g_K^0 \leq \max\left\{g_0(0), K_2^{\frac{1}{3}}\right\},
            \\[1mm] \min\left\{g_0(0)^3, K_1\right\}\min\left\{g_0(0)^{-2}, K_2^{-\frac{2}{3}}\right\}\leq&\, f_K^0\leq \max\left\{g_0(0)^3, K_2\right\}\max\left\{g_0(0)^{-2}, K_1^{-\frac{2}{3}}\right\}.
        \end{aligned}
        $$
        Moreover, as $K\to \infty$, the approximate initial data satisfy the following convergence properties in $L^2$:
        $$
        \begin{aligned}
            (u_K^0,v_K^0-1,f_K^0-1,g_K^0-1)
            &\to(u_0,v_0-1,f_0-1,g_0-1),\\[1mm]
            ((r_K^0)^2\partial_xu_K^0,(r_K^0)^2\partial_xv_K^0)
            &\to(r_0^2\partial_xu_0,r_0^2\partial_xv_0),\\[1mm]
            ((r_K^0)^2\partial_xf_K^0,(r_K^0)^2\partial_xg_K^0)
            &\to(r_0^2\partial_xf_0,r_0^2\partial_xg_0),\\[1mm]
            (r_K^0)^4\partial_x^2u_K^0
            &\to r_0^4\partial_x^2u_0.
        \end{aligned}
        $$
    \end{lemma}
    \begin{proof}
        From $K_1\leq v_0\leq K_2$, we have
        $$K_1 \int_0^K\phi_K(y)\,\mathrm{d}y\leq \int_0^Kv_0(y)\phi_K(y)\,\mathrm{d}y\leq K_2 \int_0^K\phi_K(y)\,\mathrm{d}y.$$
        Substituting this into the definition of $\lambda_K$ yields
        $$\min\left\{g_0(0)^3, K_1\right\}\leq  \lambda_K \leq \max\left\{g_0(0)^3, K_2\right\}.$$
        Since $v_K^0$ is a pointwise convex combination of $v_0$ and $\lambda_K$, the same bounds hold for $v_K^0$. By the construction of $g_K^0$ and $f_K^0$, their positive upper and lower bounds follow immediately from those of $v_K^0$.

        We first prove the convergence of $v_K^0$ and $u_K^0$. For any fixed $R>0$ and sufficiently large $K$, we have
        $$
        \begin{aligned}
            \frac1{\sqrt K}\left|\int_0^K\left[v_0(y)-1\right]\phi_K(y)\,\mathrm{d}y\right|
            &\leq\frac1{\sqrt K}\int_0^R|v_0(y)-1|\,\mathrm{d}y
            +\frac1{\sqrt K}\int_R^K|v_0(y)-1|\phi_K(y)\,\mathrm{d}y\\[1mm]
            &\leq\frac{\sqrt R}{\sqrt K}\left\|v_0-1\right\|_{L^2(0,R)}
            +\left\|v_0-1\right\|_{L^2(R,\infty)}.
        \end{aligned}
        $$
        Letting $K\to\infty$ and then $R\to\infty$, we obtain
        $$\frac1{\sqrt K}\left|\int_0^K\left[v_0(y)-1\right]\phi_K(y)\,\mathrm{d}y\right|\to 0, \quad K\to \infty.$$
        Since
        $$
            \lambda_K-1=\frac{\left[g_0(0)^3-1\right]r_1^3+3g_0(0)^3\int_0^K\left[v_0(y)-1\right]\phi_K(y)\,\mathrm{d}y}{r_1^3+3g_0(0)^3\int_0^K\phi_K(y)\,\mathrm{d}y},
        $$
        and $\int_0^K\phi_K(y)\,\mathrm{d}y\geq \frac{1}{2}K$,
        it follows that
        \begin{equation}
            \label{Tail_constant_decay}
            \sqrt K\,(\lambda_K-1)\to 0,
            \quad
            \sqrt K\,|\lambda_K-1|
            \leq C\left(|g_0(0)-1|+\|v_0-1\|\right).
        \end{equation}
        Observing that
        $$
            v_K^0-v_0=(1-\phi_K)\left[(\lambda_K-1)-(v_0-1)\right],
        $$
        we deduce
        \begin{equation}
            \label{Approx_v_convergence}
            \left\|v_K^0-v_0\right\|_{L^2(0,K)}^2
            \leq C \|v_0-1\|_{L^2(K/2,\infty)}^2
            +C K|\lambda_K-1|^2\to 0,
        \end{equation}
        and
        \begin{equation}
            \label{L2_vK_bound}
            \|v_K^0-1\|_{L^2(0,K)}^2
            \leq C\left(\left\|v_0-1\right\|^2+\left|g_0(0)-1\right|^2\right).
        \end{equation}
        From $u_K^0=u_0\phi_K$, we immediately obtain
        $\left\|u_K^0\right\|_{L^2(0,K)}^2\leq\left\|u_0\right\|^2$ and $u_K^0 \to u_0$.
        On the support of $\phi_K'$, we have $\frac{1}{2}K\leq x \leq K$; thus, by the definition of $r_K^0$, the bounds on $v_K^0$, and the properties of the cut-off function $\phi_K$, it holds that
        $$(r_K^0)^2\left|\phi_K'\right|\leq C K^{-\frac{1}{3}},$$ which gives
        \begin{equation}
            \label{Approx_vx_convergence}
            \begin{aligned}
                \|(r_K^0)^2(v_0-\lambda_K)\phi_K'\|_{L^2(0,K)}
                &\leq CK^{-\frac13}\|v_0-1\|
                +CK^{\frac16}|\lambda_K-1| \to 0.
            \end{aligned}
        \end{equation}
        From
        $$
            \partial_xv_K^0=\phi_K\partial_xv_0+(v_0-\lambda_K)\phi_K'
        $$
        and \eqref{Approx_vx_convergence}, we immediately obtain
        $$
            (r_K^0)^2\partial_xv_K^0
            \to r_0^2\partial_xv_0.
        $$
        Similarly, from
        $$
        \begin{aligned}
            \partial_xu_K^0&=\phi_K\partial_xu_0+u_0\phi_K',\\[1mm]
            \partial_x^2u_K^0&=\phi_K\partial_x^2u_0
            +2\phi_K'\partial_xu_0+\phi_K''u_0,
        \end{aligned}
        $$
        we obtain the convergence of the two weighted derivatives of $u_K^0$.

        Next, we prove the convergence of $g_K^0$ and $f_K^0$. Using the definition of $g_K^0(x)$, we have
        \begin{equation}
            \label{L2_gK}
            \begin{aligned}[b]
                \left[g_K^0(x)\right]^3-1=\frac{\left(g_0(0)^3-1\right)r_1^3}{r_1^3+3g_0(0)^3 x}
                +3g_0(0)^3\frac{\int_0^x \left(v_K^0(y)-1\right)\,\mathrm{d}y}{r_1^3+3g_0(0)^3 x}.
            \end{aligned}
        \end{equation}
        The one-dimensional Hardy's inequality on $(0,K)$ then yields
        \begin{equation}
            \label{L2_gK_2}
            \left\|\frac{\int_0^x \left(v_K^0(y)-1\right)\,\mathrm{d}y}{r_1^3+3g_0(0)^3 x}\right\|_{L^2(0,K)}\leq \frac{2}{3}g_0(0)^{-3}\left\|v_K^0-1\right\|_{L^2(0,K)}.
        \end{equation}
        Combining this with the uniform positive upper and lower bounds of $g_K^0$ and \eqref{L2_vK_bound} gives
        \begin{equation}
            \label{L2_gK_3}
            \|g_K^0-1\|_{L^2(0,K)}^2
            \leq C\left(\|v_0-1\|^2+\left|g_0(0)-1\right|^2\right).
        \end{equation}
        Since
        \begin{equation}
            \label{L2_fK}
            f_K^0-1=(g_K^0)^{-2}(v_K^0-1)
            +(g_K^0)^{-2}(1+g_K^0)(1-g_K^0),
        \end{equation}
        we have
        \begin{equation}
            \label{L2_fK_2}
            \|f_K^0-1\|_{L^2(0,K)}^2
            \leq C\left(\|v_0-1\|^2+\left|g_0(0)-1\right|^2\right).
        \end{equation}
        From
        $$
            \left[g_K^0(x)\right]^3-\left[g_0(x)\right]^3=3g_0(0)^3\frac{\int_0^x \left[v_K^0(y)-v_0(y)\right]\,\mathrm{d}y}{r_1^3+3g_0(0)^3 x},
        $$
        and
        $$
            f_K^0-f_0=\left(v_K^0-v_0\right)\left(g_K^0\right)^{-2}-v_0\left(g_K^0\right)^{-2}g_0^{-2}\left(g_K^0+g_0\right)\left(g_K^0-g_0\right),
        $$
        we deduce that
        $$g_K^0-1\to g_0-1, \quad f_K^0-1\to f_0-1.$$
        Using the structural identities
        $$
            r^2\partial_xg=\frac gr(v-g^3),\qquad
            r^2\partial_xf=g^{-2}r^2\partial_xv
            -2vg^{-3}r^2\partial_xg,
        $$
        we obtain the convergence of the weighted derivatives of $f_K^0$ and $g_K^0$.
    \end{proof}

    With initial data $(v_K^0, u_K^0, f_K^0, g_K^0)$ and the boundary condition
    \begin{equation}
        \label{Boundary_approx}
        u(0,t)=u(K,t)=0,
    \end{equation}
    we consider the initial-boundary value problem for system \eqref{Main_eq} on $(0,K)\times(0,T)$. By standard iteration arguments, we have the following local existence result for this approximate problem:
    \begin{lemma}
        \label{Local_approx}
        Under the assumptions of Theorem \ref{Main_theorem}, for each fixed $K$, there exists a local existence time $T_0(K)>0$ such that system \eqref{Main_eq}, supplemented with the initial data $(v_K^0, u_K^0, f_K^0, g_K^0)$ and boundary conditions \eqref{Boundary_approx}, admits a unique classical solution $(v_K, u_K, f_K, g_K)$ on $(0,K)\times (0, T_0)$ satisfying
        $$f_K, v_K, \partial_t v_K \in C^{1+\alpha,\frac{1+\alpha}{2}}([0,K]\times [0, T_0]), \quad g_K, u_K \in C^{2+\alpha,1+\frac{\alpha}{2}}([0,K]\times [0, T_0]).$$
    \end{lemma}
    Next, we establish \textit{a priori} estimates uniform in $K$ for the approximate solutions. These estimates allow us both to extend the approximate solutions to any given time $T>0$ and to construct the solution on $x\in \mathbb{R}^+$ by passing to the limit $K \to \infty$.

    \section{\textit{A priori} estimates for the approximate solutions}
    \label{Sec_approx_estimate}
    In this section, we derive \textit{a priori} estimates uniform in $K$ for  $\left(u_K, v_K, f_K, g_K\right)$. Where no confusion arises, we drop the subscript $K$ and denote the approximate solution simply by $\left(u, v, f, g\right)$.

    \subsection{Basic energy estimate}
    In the following lemma, we establish the basic energy estimate for the approximate solution and deduce several useful conclusions. For brevity, we set
    $$E_0:=\left\|u_0\right\|^2+\left\|v_0-1\right\|^2+\left|g_0(0)-1\right|^2.$$
    \begin{lemma}
        \label{Basic_energy_lemma}
        There exists a positive constant $C_0=C_0(a, \gamma, r_1, K_1, K_2, g_0(0))$ such that
        \begin{equation}
            \label{Energy_ineq1}
            \begin{aligned}[b]
                &\int_0^{K}\left[u^2+(f-1)^2+(g-1)^2\right]\,\mathrm{d}x+\nu\int_0^t\int_0^K v^{-1}\left[\partial_x(r^2 u)\right]^2\,  \mathrm{d}x\mathrm{d}s
                \leq C_0 E_0.
            \end{aligned}
        \end{equation}
    \end{lemma}
    \begin{proof}
        First, using system \eqref{Main_eq}, we compute the basic energy identity:
        \begin{equation}
            \label{Basic_norm}
            \begin{aligned}[b]
                &\frac{1}{2}\frac{\mathrm{d}}{\mathrm{d}t}\int_0^K u^2 \, \mathrm{d}x+\frac{\mathrm{d}}{\mathrm{d}t}\int_0^K \left[\frac{a}{\gamma-1}(fg^2)^{1-\gamma}+(a-1)fg^2+\frac{1}{2}f^2+g^2-\frac{(2a+1)\gamma-1}{2(\gamma-1)} \right]\, \mathrm{d}x
                \\[1mm]=&\int_0^K \left[u\partial_t u-av^{-\gamma}\partial_t v +(a-1)\partial_t v+f\partial_t f +2g \partial_t g\right]\,  \mathrm{d}x
                \\[1mm]=&\int_0^K \left[\nu r^2 u \partial_x\left(v^{-1}\partial_x\left(r^2 u\right)\right)
                -\partial_{x}\left(av^{-\gamma}r^2 u\right)+(a-1)\partial_x(r^2 u)+\partial_x\left(f g^{-2} r^2 u\right)\right]\, \mathrm{d}x
                \\[1mm]=&-\nu \int_0^K v^{-1}\left[\partial_x(r^2 u)\right]^2\,  \mathrm{d}x.
            \end{aligned}
        \end{equation}
        Defining the potential energy density function
        $$\Phi(f, g):=\frac{a}{\gamma-1}(fg^2)^{1-\gamma}+(a-1)fg^2+\frac{1}{2}f^2+g^2-\frac{(2a+1)\gamma-1}{2(\gamma-1)},$$
        and integrating \eqref{Basic_norm} over $(0, t)$ in time, we obtain
        \begin{equation}
            \label{Basic_identity}
            \begin{aligned}[b]
                &\int_0^K \left(\frac{1}{2}u^2 +\Phi(f, g)\right)\,  \mathrm{d}x+\nu \int_0^t\int_0^K v^{-1}\left[\partial_x(r^2 u)\right]^2\,  \mathrm{d}x\mathrm{d}s
                \\[1mm] =&\int_0^K \left(\frac{1}{2}\left(u_K^0\right)^2 +\Phi(f_K^0, g_K^0)\right)\,  \mathrm{d}x \leq \frac{1}{2}\left\|u_0\right\|^2+\int_0^K \Phi(f_K^0, g_K^0)\,  \mathrm{d}x.
            \end{aligned}
        \end{equation}

        For $\Phi(f,g)$, direct calculation gives
        $$
        \begin{aligned}
        \Phi_f &= -a f^{-\gamma} g^{2-2\gamma} + (a-1)g^2 + f,  \\[1mm]
        \Phi_g &= -2a f^{1-\gamma} g^{1-2\gamma} + 2(a-1)fg + 2g,
        \end{aligned}
        $$
        and hence
        $$\Phi(1,1)=\Phi_f(1,1)=\Phi_g(1,1)=0.$$
        Therefore, by Taylor's expansion and the uniform boundedness of $f_K^0$ and $g_K^0$,
        there exists a positive constant $C_1'$, independent of $K$ and depending only on $a$, $\gamma$, $K_1$, $K_2$, and $g_0(0)$, such that
        \begin{equation}
            \label{Initial_Phi}
                \int_0^K \Phi(f_K^0, g_K^0)\,  \mathrm{d}x \leq C_1' \int_0^K \left[\left(f_K^0-1\right)^2+\left(g_K^0-1\right)^2\right]\,\mathrm{d}x.
        \end{equation}
        By \eqref{L2_gK_3} and \eqref{L2_fK_2}, the right-hand side of \eqref{Initial_Phi} is uniformly bounded in $K$. However, $\Phi(f,g)$ is indefinite.
        Indeed, setting $f=g$ gives
        $$\Phi=\frac{a}{\gamma-1}f^{3-3\gamma}+(a-1)f^3+\frac{3}{2}f^2-\frac{(2a+1)\gamma-1}{2(\gamma-1)},$$
        which is clearly negative for sufficiently large $f$ when $a<1$.

        To overcome the non-positivity of $\Phi$, inspired by the basic energy estimate for the 2D non-spherically symmetric system in \cite{Hu}, we use the structural relations of $r$ and $g$ to deduce
        \begin{equation}
            \label{Psi_identity}
            \begin{aligned}[b]
                &\partial_x\left(\frac{1}{3}r^3-r^3g^{-2}+\frac{1}{2}r^3g^{-3}+\frac{1}{2}x\right)
                \\[1mm]=&\,3\left(\frac{1}{3}-g^{-2}+\frac{1}{2}g^{-3}\right)r^2\partial_x r+r^3\left(2g^{-3}-\frac{3}{2}g^{-4}\right)\partial_x g+\frac{1}{2}
                \\[1mm]=&\left(1-3g^{-2}+\frac{3}{2}g^{-3}\right)fg^2+\left(2g^{-3}-\frac{3}{2}g^{-4}\right)\left(fg^2-g^3\right)g+\frac{1}{2}
                \\[1mm]=&\,fg^2-f-2g+2.
            \end{aligned}
        \end{equation}
        Define
        $$\Psi(f,g):=fg^2-f-2g+2.$$
        Integrating \eqref{Psi_identity} with respect to $x$ over $(0,K)$ then yields
        \begin{equation}
            \label{Psi_identity2}
            \begin{aligned}[b]
                \int_0^K\Psi(f,g) \,\mathrm{d}x=&\left.\left(\frac{1}{3}r^3-r^3g^{-2}+\frac{1}{2}r^3g^{-3}+\frac{1}{2}x\right)\right|_0^K
                \\[1mm]=&\left.\left(\frac{1}{3}r^3-r^3g^{-2}+\frac{1}{2}r^3g^{-3}+\frac{1}{2}x\right)\right|_{x=K}-r_1^3\left[\frac{1}{3}-g_0(0)^{-2}+\frac{1}{2}g_0(0)^{-3}\right].
            \end{aligned}
        \end{equation}
        From $\eqref{Main_eq}_{1}$ and the boundary condition \eqref{Boundary_approx}, we have the mass conservation law
        \begin{equation}
            \label{Mass_con}
            \int_0^K v(x,t)\,\mathrm{d}x=\int_0^K v_K^0(x)\,\mathrm{d}x,
        \end{equation}
        and therefore
        $$r(K,t)=r_K^0(K), \quad g(K,t)=g_K^0(K).$$
        Setting
        $$ n_K:=g_0(0)^{-3}r_1^3+3K, $$
        we have $K=\frac{1}{3}\left[n_K-g_0(0)^{-3}r_1^3\right]$.
        By the definitions of the approximate initial data \eqref{Approx_data} and $\lambda_K$, it holds that
        $$\left[r_K^0(K)\right]^3=\lambda_K n_K, \quad \left[g_K^0(K)\right]^{-1}=\lambda_K^{-\frac{1}{3}},$$
        and hence
        \begin{equation}
            \label{Psi_identity3}
            \begin{aligned}[b]
                \left.\left(\frac{1}{3}r^3-r^3g^{-2}+\frac{1}{2}r^3g^{-3}+\frac{1}{2}x\right)\right|_{x=K}=&\,\frac{1}{3}\lambda_K n_K-\lambda_K^{\frac{1}{3}}n_K+\frac{2}{3}n_K-\frac{1}{6}r_1^3g_0(0)^{-3}
                \\=&\,\frac{n_K}{3}\left(\lambda_K-3\lambda_K^{\frac{1}{3}}+2\right)-\frac{1}{6}r_1^3g_0(0)^{-3}
                \\=&\,\frac{n_K}{3}\left(\lambda_K^{\frac{1}{3}}+2\right)\left(\lambda_K^{\frac{1}{3}}-1\right)^2-\frac{1}{6}r_1^3g_0(0)^{-3}.
            \end{aligned}
        \end{equation}
        By \eqref{Tail_constant_decay}, for sufficiently large $K$, we have
        $$\frac{n_K}{3}\left(\lambda_K^{\frac{1}{3}}+2\right)\left(\lambda_K^{\frac{1}{3}}-1\right)^2\leq C\left(\left\|v_0-1\right\|^2+\left|g_0(0)-1\right|^2\right).$$
        Substituting this inequality into \eqref{Psi_identity2} and \eqref{Psi_identity3} yields
        \begin{equation}
            \label{Psi_identity4}
            \begin{aligned}[b]
                \int_0^K\Psi(f,g) \,\mathrm{d}x\leq&\, C\left(\left\|v_0-1\right\|^2+\left|g_0(0)-1\right|^2\right)-\frac{1}{3}r_1^3+r_1^3g_0(0)^{-2}-\frac{2}{3}r_1^3g_0(0)^{-3}
                \\=&\, C\left(\left\|v_0-1\right\|^2+\left|g_0(0)-1\right|^2\right)-\frac{1}{3}r_1^3g_0(0)^{-3}\left(g_0(0)-1\right)^2\left(g_0(0)+2\right)
                \\\leq&\,C\left(\left\|v_0-1\right\|^2+\left|g_0(0)-1\right|^2\right).
            \end{aligned}
        \end{equation}

        Using $\Psi$, we compensate $\Phi$ to obtain a positive-definite energy density function. Consider the modified function $\widetilde{\Phi}(f,g):=\Phi(f,g)+\Psi(f,g)$, then
        $$
            \widetilde{\Phi}(f,g)=\frac{a}{\gamma-1}(fg^2)^{1-\gamma}+afg^2-\frac{a\gamma}{\gamma-1}+\frac{1}{2}\left(f-1\right)^2+\left(g-1\right)^2
            \geq \frac{1}{2}\left(f-1\right)^2+\left(g-1\right)^2.
        $$
        Combining \eqref{Basic_identity}, \eqref{Initial_Phi}, \eqref{Psi_identity4}, \eqref{L2_gK_3}, and \eqref{L2_fK_2}, we obtain
        \begin{equation}
            \label{Basic_ineq2}
            \int_0^K \left[\frac{1}{2}u^2 +\frac{1}{2}(f-1)^2+(g-1)^2\right]\,  \mathrm{d}x\leq\int_0^K \left(\frac{1}{2}u^2 +\widetilde{\Phi}(f, g)\right)\,  \mathrm{d}x\leq \frac{1}{2}C_0 E_0,
        \end{equation}
        where the positive constant $C_0$ depends only on $a$, $\gamma$, $r_1$, $K_1$, $K_2$, and $g_0(0)$.
        Thus, \eqref{Energy_ineq1} holds.
    \end{proof}
    \begin{remark}
        \label{rem2}
        The compensated total energy density $\frac{1}{2}u^2+\widetilde{\Phi}$ corresponds precisely to the total energy density around the constant equilibrium state of the 3D system in Lagrangian coordinates:
        $$\mathcal{E}_{total}=\frac{1}{2}u^2+\frac{a}{\gamma-1}v^{1-\gamma}+av-\frac{a\gamma}{\gamma-1}+\frac{1}{2}\left|\mathbf{F}-\mathbf{I}\right|^2.$$
        Indeed, for the 2D non-spherically symmetric case, Hu in \cite{Hu} used the divergence-type structural constraint $\nabla \cdot \left(\rho \mathbf{F}^T\right)=0$ to derive the basic energy estimate, which inspired us to compensate the energy density via a total derivative.
        With the compensated energy $\widetilde{\Phi}$, we obtain the $L^2$ energy estimates for $f-1$ and $g-1$, which form the basis for deriving uniform pointwise bounds on $v$, $f$ and $g$.
    \end{remark}

    On each integer interval $(i,i+1)$, the basic energy estimate further yields the following lemma.
    \begin{lemma}
        \label{Local_energy_lemma}
        For any non-negative integer $i\leq K-1$,
        there exist a positive constant
        $$C_1=C_1(a, \gamma, r_1, K_1, K_2, g_0(0), E_0)$$ and points $b_i(t), c_i(t) \in (i,i+1)$
        such that
        \begin{equation}
            \label{Local_energy_ineq}
            \int_i^{i+1}\left(u^2+v^{1-\gamma}+v+f^2+g^2\right)\,\mathrm{d}x\leq C_1,
        \end{equation}
        and
        \begin{equation}
            \label{Pointwise_ineq}
            u(b_i(t),t)^2\leq C_1, \quad v(c_i(t),t)^{1-\gamma}\leq C_1.
        \end{equation}
    \end{lemma}
    \begin{proof}
        Since
        $$\frac{1}{2}\left(f-1\right)^2\geq \frac{1}{4}f^2-\frac{1}{2}, \quad \left(g-1\right)^2\geq \frac{1}{2}g^2-1,$$
        we have
        $$\frac{a}{\gamma-1}v^{1-\gamma}+av+\frac{1}{4}f^2+\frac{1}{2}g^2\leq \widetilde{\Phi}(f,g)+\frac{3}{2}+\frac{a\gamma}{\gamma-1}.$$
        Consequently, by the basic energy inequality \eqref{Basic_ineq2},
        \begin{equation}
            \label{Local_energy_ineq_1}
                \int_i^{i+1} \left(\frac{1}{2}u^2 +\frac{a}{\gamma-1}v^{1-\gamma}+av+\frac{1}{4}f^2+\frac{1}{2}g^2\right)\,  \mathrm{d}x
                \leq \frac{3}{2}+\frac{a\gamma}{\gamma-1}+\frac{1}{2}C_0E_0.
        \end{equation}
        Taking
        $$C_1=\left(\frac{3}{2}+\frac{a\gamma}{\gamma-1}+\frac{1}{2}C_0E_0\right)\max\left\{4,\frac{1}{a},\frac{\gamma-1}{a}\right\},$$
        we establish \eqref{Local_energy_ineq}. Moreover, by the mean value theorem for integrals, there exist $b_i(t), c_i(t) \in (i,i+1)$ satisfying \eqref{Pointwise_ineq}.
    \end{proof}

    \subsection{Upper and lower bounds for \texorpdfstring{$f,g,v$}{f, g, v}}
    In this subsection, we establish positive upper and lower bounds for $f$, $g$, and $v$ independent of $K$. To obtain these bounds, we adopt the following strategy: first, we derive a positive lower bound for $g$; next, we use this lower bound to obtain upper bounds for $v$ and $g$; finally, we use these estimates to obtain a positive lower bound for $v$, from which the positive upper and lower bounds for $f$ follow immediately.

    First, using the $L^2$ estimates for $f-1$ and $g-1$ from Lemma \ref{Basic_energy_lemma}, we immediately obtain a positive lower bound for $g$.
    \begin{lemma}
        \label{Bounds_g_lemma}
        There exists a positive constant $\underline{g}=\underline{g}(a, \gamma, r_1, K_1, K_2, g_0(0), E_0)$ such that
        $$\underline{g}\leq g(x, t), \quad \forall (x,t) \in (0,K)\times (0,T).$$
    \end{lemma}
    \begin{proof}
        For any $(x,t) \in (0,K)\times (0,T)$, we partition the interval $(0,x)$ as
        $$Q_1(x, t):=\left\{y\, |\,0<g(y, t)\leq 2, \ 0<y<x\right\}, \quad Q_2(x, t):=\left\{y\, |\,g(y, t)> 2, \ 0<y<x\right\}.$$
        Using this partition, we derive a lower bound for $r(x,t)$:
        \begin{equation}
            \label{Estimate_r1}
            \begin{aligned}[b]
                r(x, t)^3=&\,r_1^3+3\int_0^x v(y, t)\,  \mathrm{d}y
                \\[1mm]=&\,r_1^3+3x+3\int_{Q_1(x, t)} \left(fg^2-1\right)\,  \mathrm{d}y+3\int_{Q_2(x, t)} \left(fg^2-1\right)\,  \mathrm{d}y
                \\[1mm]=&\,r_1^3+3x+3\int_{Q_1(x, t)} \left[g^2\left(f-1\right)+(g+1)(g-1)\right]\,  \mathrm{d}y+3\int_{Q_2(x, t)} \left(fg^2-1\right) \,  \mathrm{d}y
                \\[1mm]\geq&\,r_1^3+3x-3\int_{Q_1(x, t)}\left(4|f-1|+3|g-1|\right)\,  \mathrm{d}y+3\int_{Q_2(x, t)} (4f-4)\,  \mathrm{d}y
                \\[1mm]\geq&\,r_1^3+3x-12\int_{Q_1(x, t)}|f-1|\,  \mathrm{d}y-12\int_{Q_2(x, t)} |f-1|\,  \mathrm{d}y
                -9\int_{Q_1(x, t)}|g-1|\,  \mathrm{d}y
                \\[1mm]\geq&\,r_1^3+3x-\int_{0}^{x}\left(12|f-1|+9|g-1|\right)\,  \mathrm{d}y.
            \end{aligned}
        \end{equation}
        Applying H\"older's inequality and Lemma \ref{Basic_energy_lemma}, we obtain
        \begin{equation}
            \label{Estimate_r2}
            \begin{aligned}[b]
                r(x, t)^3\geq&\, r_1^3+3x-\left(\int_{0}^{x}\left(12^2+9^2\right)\,  \mathrm{d}y\right)^{\frac{1}{2}}\left(\int_{0}^{x}\left(|f-1|^2+|g-1|^2\right)\,  \mathrm{d}y\right)^{\frac{1}{2}}
                \\[1mm] \geq&\, r_1^3+3x-15C_0^{\frac{1}{2}}E_0^{\frac{1}{2}}x^{\frac{1}{2}}.
            \end{aligned}
        \end{equation}
        On the one hand, when $x\geq 225C_0E_0$,
        it follows from \eqref{Estimate_r2} that
        $$r^3(x, t)\geq r_1^3+2x.$$
        Substituting this into the expression for $g$ in \eqref{Structure} yields
        \begin{equation}
            \label{Bounds_g1}
            g(x, t)^3\geq \frac{g_0(0)^3(r_1^3+2x)}{r_1^3+3g_0(0)^3x}\geq \min\left\{\frac{2}{3},  g_0(0)^3\right\}.
        \end{equation}
        On the other hand, when
        $0<x<225C_0E_0$,
        using $r\geq r_1$, we have
        \begin{equation}
            \label{Bounds_g2}
            g(x, t)^3\geq \frac{g_0(0)^3r_1^3}{r_1^3+675g_0(0)^3C_0E_0}.
        \end{equation}
        Setting
        $$\underline{g}=\min\left\{\left(\frac{2}{3}\right)^{\frac{1}{3}}, \frac{g_0(0)r_1}{\left(r_1^3+675g_0(0)^3C_0E_0\right)^{\frac{1}{3}}}\right\},$$
        we conclude that
        $$\underline{g}\leq g(x, t), \quad \forall (x,t) \in (0,K)\times (0,T).$$
    \end{proof}
    Next, using the positive lower bound for $g$ to overcome the potential singularity of $\partial_x\left(fg^{-2}\right)$ in the momentum equation, we derive upper bounds for $v$ and $g$.
    \begin{lemma}
        \label{Bounds_v_lemma}
        There exist positive constants $\overline{v}$ and $\overline{g}$, depending on
        $$a,\ \gamma,\ \nu,\ r_1,\ K_1,\ K_2,\ g_0(0),\ T,\ E_0,$$
        such that
        $$v(x, t)\leq \overline{v}, \quad g(x,t)\leq \overline{g}, \quad \forall (x,t) \in (0,K)\times (0,T).$$
    \end{lemma}
    \begin{proof}
        Define the effective viscous flux
        $$\sigma(x,t):=\nu \partial_t \ln v(x,t)-av^{-\gamma}(x,t)+fg^{-2}(x,t).$$
        Then $\eqref{Main_eq}_2$ can be rewritten as
        \begin{equation}
            \label{Rewrite_1}
            -\partial_x \sigma=-r^{-2}\partial_t u+2r^{-3}(f^2-g^2).
        \end{equation}
        For any non-negative integer $i \leq K-1$ and any two points $x, y \in (i,i+1)$, integrating \eqref{Rewrite_1} between $x$ and $y$ yields
        \begin{equation}
            \label{Integral_xy}
            \sigma(x,t)=\sigma(y,t)-\int_x^y r^{-2}\partial_t u(z,t)\,\mathrm{d}z
            +\int_x^y 2r^{-3}(f^2-g^2)(z,t)\,\mathrm{d}z.
        \end{equation}
        Integrating \eqref{Integral_xy} with respect to $y$ over $[i,i+1]$, we obtain
        \begin{equation}
            \label{Integral_i}
            \sigma(x,t)=\int_i^{i+1}\sigma(y,t)\, \mathrm{d}y-\int_i^{i+1}\int_x^y r^{-2}\partial_t u(z,t)\,\mathrm{d}z\, \mathrm{d}y
            +\int_i^{i+1}\int_x^y 2r^{-3}(f^2-g^2)(z,t)\,\mathrm{d}z\, \mathrm{d}y.
        \end{equation}
        Rewriting the second term on the right-hand side as a total time derivative gives
        \begin{equation}
            \label{Second_term}
            -\int_i^{i+1}\int_x^y r^{-2}\partial_t u(z,t)\,\mathrm{d}z\, \mathrm{d}y=-\frac{\mathrm{d}}{\mathrm{d}t}\int_i^{i+1}\int_x^y r^{-2}u(z,t)\,\mathrm{d}z\, \mathrm{d}y
            -\int_i^{i+1}\int_x^y 2 r^{-3}u^2(z,t)\,\mathrm{d}z\, \mathrm{d}y.
        \end{equation}
        Substituting \eqref{Second_term} and the definition of $\sigma$ into \eqref{Integral_i}, we obtain
        \begin{equation}
            \label{Organization}
            \begin{aligned}[b]
                \sigma(x,t)=&\int_i^{i+1}\left[\nu\partial_t \ln v(y,t)- av^{-\gamma}(y,t)+fg^{-2}(y,t)\right]\,\mathrm{d}y-\frac{\mathrm{d}}{\mathrm{d}t}\int_i^{i+1}\int_x^y r^{-2}u(z,t)\,\mathrm{d}z\, \mathrm{d}y
                \\[1mm]&-\int_i^{i+1}\int_x^y 2 r^{-3}u^2(z,t)\,\mathrm{d}z\, \mathrm{d}y
                +\int_i^{i+1}\int_x^y 2r^{-3}(f^2-g^2)(z,t)\,\mathrm{d}z\, \mathrm{d}y
                \\[1mm]=&-\int_i^{i+1}av^{-\gamma}(y,t)\,\mathrm{d}y+\frac{\mathrm{d}}{\mathrm{d}t}\int_i^{i+1}\left[\nu \ln v(y,t)-\int_x^y r^{-2}u(z,t)\,\mathrm{d}z\right] \,\mathrm{d}y
                \\[1mm]&+\int_i^{i+1}\left[fg^{-2}(y,t)-2\int_x^yr^{-3}\left(u^2-f^2+g^2\right)(z,t)\, \mathrm{d}z\right]\,\mathrm{d}y.
            \end{aligned}
        \end{equation}
        Defining
        $$
        \begin{aligned}
            Y_i(x,t):=& \int_i^{i+1}\left[\nu \ln v(y,t)-\int_x^y r^{-2}u(z,t)\,\mathrm{d}z\right] \,\mathrm{d}y,
            \\[1mm]M_i(x,t):= & \int_i^{i+1}\left[fg^{-2}(y,t)-2\int_x^yr^{-3}\left(u^2-f^2+g^2\right)(z,t)\, \mathrm{d}z\right]\,\mathrm{d}y,
        \end{aligned}
        $$
        we can write \eqref{Organization} as
        \begin{equation}
            \label{Upper_bound1}
            \sigma(x,t)=-\int_i^{i+1}av^{-\gamma}(y,t)\,\mathrm{d}y+\frac{\mathrm{d}}{\mathrm{d}t}Y_i(x,t)+M_i(x,t).
        \end{equation}

        We now show that $Y_i$ and $M_i$ are uniformly bounded.
        Noting that $|\ln v|\leq C(v+v^{1-\gamma})$, it follows from Lemma \ref{Local_energy_lemma} that
        \begin{equation}
            \label{Y_bound}
            \begin{aligned}[b]
                |Y_i(x,t)|\leq& \int_i^{i+1}\left[ \nu|\ln v(y,t)|+\int_i^{i+1} r_1^{-2}|u(z,t)|\,\mathrm{d}z\right] \,\mathrm{d}y
                \\[1mm]\leq&\, C_2\int_i^{i+1}\left(v+v^{1-\gamma}+u^2+1\right)\,\mathrm{d}y\leq C_2(C_1+1),
            \end{aligned}
        \end{equation}
        where the positive constant $C_2$ depends only on $\gamma$, $\nu$, and $r_1$. To show that $M_i$ is uniformly bounded in $K$, we need to control the integral of $fg^{-2}$ over $[i,i+1]$.
        By Lemma \ref{Bounds_g_lemma}, $fg^{-2}\leq f \underline{g}^{-2}$, then
        \begin{equation}
            \label{M_bound}
            \begin{aligned}[b]
                |M_i(x,t)|\leq \frac{1}{2}\underline{g}^{-2}\int_i^{i+1}\left(f^2+1\right)\, \mathrm{d}y+2r_1^{-3}\int_i^{i+1}\left(u^2+f^2+g^2\right)\, \mathrm{d}y\leq C_3 (C_1+1),
            \end{aligned}
        \end{equation}
        where $C_3=\frac{1}{2}\underline{g}^{-2}+2r_1^{-3}$.

        Substituting the definition of $\sigma$ into \eqref{Upper_bound1} gives
        \begin{equation}
            \label{Upper_bound4}
            \nu \partial_t \ln v(x,t)-av^{-\gamma}(x,t)+fg^{-2}(x,t)=-\int_i^{i+1}av^{-\gamma}(y,t)\,\mathrm{d}y+\frac{\mathrm{d}}{\mathrm{d}t}Y_i(x,t)+M_i(x,t),
        \end{equation}
        and hence
        \begin{equation}
            \label{Upper_bound2}
            \nu v^{-1}\partial_t v - a v^{-\gamma} \leq \frac{\mathrm{d}}{\mathrm{d}t}Y_i(x,t)+M_i(x,t)\triangleq N_i(x,t).
        \end{equation}
        By \eqref{Y_bound} and \eqref{M_bound}, for any $t_1,t_2 \in (0,T)$, we have
        \begin{equation}
            \label{N_bound}
            \begin{aligned}[b]
                \int_{t_1}^{t_2}N_i(x,s)\,\mathrm{d}s&=Y_i(x,t_2)-Y_i(x,t_1)+\int_{t_1}^{t_2}M_i(x,s)\,\mathrm{d}s
                \\[1mm]&\leq (2C_2+C_3 T)(C_1+1).
            \end{aligned}
        \end{equation}
        Let $h(x, t) = v(x, t)^\gamma$, so that $\partial_t h = \gamma v^{\gamma-1} \partial_t v$. 
        
        Multiplying both sides of \eqref{Upper_bound2} by $\frac{\gamma}{\nu} v^{\gamma}$, we arrive at a first-order linear ordinary differential inequality for $h$:
        \begin{equation}
            \label{Inequality_h}
            \partial_t h \leq \frac{\gamma}{\nu} N_i h + \frac{a \gamma}{\nu}.
        \end{equation}
        Multiplying \eqref{Inequality_h} by the integrating factor $\exp\left(-\frac{\gamma}{\nu}\int_0^t N_i(x, s) \,  \mathrm{d}s\right)$ and integrating from $0$ to $t$, we find
        \begin{equation}
            \label{Exact_Integration}
            h(x, t) \leq h(x, 0) \exp\left( \frac{\gamma}{\nu} \int_0^t N_i(x, s)\,  \mathrm{d}s \right)
            + \frac{a \gamma}{\nu} \int_0^t \exp\left( \frac{\gamma}{\nu} \int_s^t N_i(x, \tau) \,  \mathrm{d}\tau \right) \mathrm{d}s.
        \end{equation}
        Using the boundedness of the initial data $v_K^0$ and estimate \eqref{N_bound} in \eqref{Exact_Integration}, and substituting the definition of $h$, we obtain
        \begin{equation}
            \label{Upper_bound3}
            v(x, t)^\gamma \leq \left(\max\left\{K_2, g_0(0)^3\right\}^{\gamma}+\frac{a \gamma}{\nu}T\right)\exp \left(\frac{\gamma}{\nu}(2C_2+C_3 T)(C_1+1)\right).
        \end{equation}
        Setting
        $$\overline{v}=\left(\max\left\{K_2, g_0(0)^3\right\}^{\gamma}+\frac{a \gamma}{\nu}T\right)^{\frac{1}{\gamma}}\exp \left(\frac{1}{\nu}(2C_2+C_3 T)(C_1+1)\right),$$
        we have
        $$v(x, t)\leq \overline{v}, \quad \forall (x,t) \in (i,i+1)\times (0,T).$$
        Since $\overline{v}$ is independent of $i$, the arbitrariness of $i$ implies that this inequality holds for all $(x,t) \in (0,K)\times (0,T)$.

        Using $v\leq \overline{v}$, we obtain
            $$r(x, t)^3=r_1^3+3\int_0^x v(y, t)\,  \mathrm{d}y\leq r_1^3+3\overline{v}x,$$
        and consequently
            $$g(x, t)^3=\frac{g_0(0)^3r(x, t)^3}{r_1^3+3g_0(0)^3x}\leq \frac{g_0(0)^3\left(r_1^3+3\overline{v}x\right)}{r_1^3+3g_0(0)^3x}.$$
        Setting
        $$\overline{g}=\max\left\{g_0(0), \overline{v}^{\frac{1}{3}}\right\},$$
        we conclude that
        $$g(x, t)\leq \overline{g}, \quad \forall (x,t) \in (0,K)\times (0,T).$$
    \end{proof}
    \begin{remark}
        \label{rem3}
        In the proof of Lemma \ref{Bounds_v_lemma}, we exploited the non-positivity of $-\int_i^{i+1}av^{-\gamma}(y,t)\,\mathrm{d}y$ and $-fg^{-2}(x,t)$ to derive inequality \eqref{Upper_bound2} and hence the upper bound for $v$. However, looking back at \eqref{Upper_bound4}, estimating the positive lower bound for $v$ requires an inequality in the opposite direction, where these two terms no longer have a ``good'' sign; moreover, Lemma \ref{Local_energy_lemma} does not provide local integrability of $v^{-\gamma}$, so we cannot directly control $\int_i^{i+1}av^{-\gamma}(y,t)\,\mathrm{d}y$. Therefore, in what follows, we establish a positive lower bound for $v$ by deriving a local derivative estimate for $v$ and applying the Newton--Leibniz formula.
    \end{remark}
    \begin{lemma}
        \label{Bounds_v_lemma2}
        There exists a positive constant $\underline{v}$, depending on
        $$a,\ \gamma,\ \nu,\ r_1,\ K_1,\ K_2,\ g_0(0),\ T,\ E_0,\ \left\|r_0^2\partial_x v_0\right\|,$$
        such that
        $$\underline{v} \leq v(x, t), \quad \forall (x,t) \in (0,K)\times (0,T).$$
    \end{lemma}
    \begin{proof}
        We rewrite $\eqref{Main_eq}_2$ as
        \begin{equation}
            \label{Rewrite_2}
            \nu \partial_t(v^{-1}\partial_x v)=r^{-2}\partial_t u-a\gamma v^{-\gamma-1}\partial_x v-g^{-4}\partial_x v+2r^{-3}(f-g)^2.
        \end{equation}
        For any non-negative integer $i\leq K-1$, multiplying \eqref{Rewrite_2} by $v^{-1}\partial_x v$ and integrating over $(i,i+1)$, we obtain
        \begin{equation}
            \label{Lower_Bound_1}
            \begin{aligned}[b]
                &\frac{\nu}{2}\frac{\mathrm{d}}{\mathrm{d}t}\int_i^{i+1}v^{-2}\left(\partial_x v\right)^2 \, \mathrm{d}x + \int_i^{i+1}a\gamma v^{-\gamma-2}\left(\partial_x v\right)^2 \,\mathrm{d}x+\int_i^{i+1}g^{-4}v^{-1}\left(\partial_x v\right)^2\,\mathrm{d}x
                \\[2mm]=&\int_i^{i+1}r^{-2}\partial_t u v^{-1}\partial_x v \,\mathrm{d}x
                +\int_i^{i+1}2r^{-3}\left(f-g\right)^2v^{-1}\partial_x v \,\mathrm{d}x.
            \end{aligned}
        \end{equation}
        For the second term on the right-hand side of \eqref{Lower_Bound_1}, since we have already proved
        $$\underline{g}\leq g\leq \overline{g},\quad v\leq \overline{v},$$
        it follows directly that
        $$
        \begin{aligned}
            (f-g)^4&\leq 4\left(v^2g^{-4}+g^2\right)\left(f^2+g^2\right)
            \\[2mm]&\leq 4\left(\overline{v}^2\underline{g}^{-4}+\overline{g}^2\right)\left(f^2+g^2\right)\leq C(T)\left(f^2+g^2\right).
        \end{aligned}
        $$
        Hence, by Cauchy's inequality and Lemma \ref{Local_energy_lemma},
        \begin{equation}
            \begin{aligned}[b]
                \label{Lower_Bound_2}
                \int_i^{i+1}2r^{-3}\left(f-g\right)^2v^{-1}\partial_x v \,\mathrm{d}x
                \leq&\, C(T)\int_i^{i+1}(f^2+g^2)\,\mathrm{d}x+\int_i^{i+1}v^{-2}\left(\partial_x v\right)^2\,\mathrm{d}x
                \\[1mm]\leq&\, C(T)+\int_i^{i+1}v^{-2}\left(\partial_x v\right)^2\,\mathrm{d}x.
            \end{aligned}
        \end{equation}
        For the first term on the right-hand side of \eqref{Lower_Bound_1}, we have
        \begin{equation}
            \label{Lower_Bound_3}
            \begin{aligned}[b]
                \int_i^{i+1}r^{-2}\partial_t u v^{-1}\partial_x v \,\mathrm{d}x =&\,\frac{\mathrm{d}}{\mathrm{d}t}\int_i^{i+1}r^{-2}uv^{-1}\partial_x v \,\mathrm{d}x+\int_i^{i+1}2r^{-3}u^2v^{-1}\partial_x v\,\mathrm{d}x
                \\[1mm]&-\int_i^{i+1}r^{-2}u\partial_t \left(v^{-1}\partial_x v\right)\,\mathrm{d}x
                \\[1mm]\triangleq &\,\frac{\mathrm{d}}{\mathrm{d}t}\int_i^{i+1}r^{-2}uv^{-1}\partial_x v \,\mathrm{d}x+I_1+I_2.
            \end{aligned}
        \end{equation}
        By Cauchy's inequality and Lemma \ref{Local_energy_lemma}, we estimate $I_1$ as
        \begin{equation}
            \label{I_1}
            \begin{aligned}[b]
                I_1=&\int_i^{i+1}2r^{-3}u^2v^{-1}\partial_x v\,\mathrm{d}x
                \\[1mm]\leq&\, C\max_{i\leq x\leq i+1}u^2\int_i^{i+1}u^2\,\mathrm{d}x+\int_i^{i+1}v^{-2}\left(\partial_x v\right)^2\,\mathrm{d}x
                \\[1mm]\leq&\, C\max_{i\leq x\leq i+1}u^2+\int_i^{i+1}v^{-2}\left(\partial_x v\right)^2\,\mathrm{d}x.
            \end{aligned}
        \end{equation}
        For $I_2$, we substitute equation \eqref{Rewrite_2} to obtain
        \begin{equation}
            \label{I_2_0}
            \begin{aligned}[b]
                I_2=&-\int_i^{i+1}r^{-2}u\partial_t \left(v^{-1}\partial_x v\right)\,\mathrm{d}x
                \\[1mm]=&-\nu^{-1}\int_i^{i+1}r^{-2}u\left[r^{-2}\partial_t u-a\gamma v^{-\gamma-1}\partial_x v-g^{-4}\partial_x v+2r^{-3}(f-g)^2\right]\,\mathrm{d}x
                \\[1mm]=&-\frac{1}{2}\nu^{-1}\frac{\mathrm{d}}{\mathrm{d}t}\int_i^{i+1}r^{-4}u^2\,\mathrm{d}x-2\nu^{-1}\int_i^{i+1}r^{-5}u^3\,\mathrm{d}x+a\gamma \nu^{-1}\int_i^{i+1}r^{-2}uv^{-\gamma-1}\partial_x v\,\mathrm{d}x
                \\[1mm]&+\nu^{-1}\int_i^{i+1}r^{-2}u g^{-4}\partial_x v \,\mathrm{d}x-2\nu^{-1}\int_i^{i+1}r^{-5}u(f-g)^2\,\mathrm{d}x.
            \end{aligned}
        \end{equation}
        Applying Lemma \ref{Local_energy_lemma}, the upper and lower bounds of $g$, and the upper bound of $v$, we further deduce
        \begin{equation}
            \label{I_2}
            \begin{aligned}[b]
                I_2\leq&-\frac{1}{2}\nu^{-1}\frac{\mathrm{d}}{\mathrm{d}t}\int_i^{i+1}r^{-4}u^2\,\mathrm{d}x+C(1+\max_{i\leq x\leq i+1}u^2)\int_i^{i+1} u^2 \,\mathrm{d}x+\frac{1}{2} \int_i^{i+1} a \gamma v^{-\gamma-2}\left(\partial_x v\right)^2\,\mathrm{d}x
                \\[1mm]&+C\int_i^{i+1}v^{-\gamma}u^2\,\mathrm{d}x+C\int_i^{i+1}v^{\gamma+2}u^2\,\mathrm{d}x+C\int_i^{i+1}(f-g)^4 \,\mathrm{d}x+C(T)
                \\[1mm]\leq& -\frac{1}{2}\nu^{-1}\frac{\mathrm{d}}{\mathrm{d}t}\int_i^{i+1}r^{-4}u^2\,\mathrm{d}x+C\max_{i\leq x\leq i+1}u^2+\frac{1}{2} \int_i^{i+1} a \gamma v^{-2-\gamma}\left(\partial_x v\right)^2\,\mathrm{d}x
                \\[1mm]&+C\int_i^{i+1}v^{-\gamma}u^2\,\mathrm{d}x+C(T).
            \end{aligned}
        \end{equation}
        For any $x\in [i,i+1]$, we have
        $$u(x,t)^2=u(b_i(t),t)^2+2\int_{b_i(t)}^{x} u(y,t)\partial_y u(y,t)\,\mathrm{d}y.$$
        Thus, by H\"older's inequality, Young's inequality, and \eqref{Pointwise_ineq} in Lemma \ref{Local_energy_lemma}, we obtain
        \begin{equation}
            \label{Lower_Bound_4}
            \begin{aligned}[b]
                \max_{i\leq x\leq i+1}u^2\leq&\, C+2\int_i^{i+1}|u\partial_x u|\,\mathrm{d}x
                \\[1mm]\leq&\,C(T)\left(1+\int_i^{i+1}v^{-1}\left(\partial_x u\right)^2\,\mathrm{d}x\right)
                \\[1mm]=&\,C(T)\left(1+\int_i^{i+1}v^{-1}r^{-4}\left[\partial_x \left(r^2 u\right)-2r^{-1}u v\right]^2\,\mathrm{d}x\right)
                \\[1mm]\leq&\,C(T)\left(1+\int_0^{K}v^{-1}\left[\partial_x \left(r^2 u\right)\right]^2\,\mathrm{d}x\right).
            \end{aligned}
        \end{equation}
        Combining \eqref{Lower_Bound_3}--\eqref{Lower_Bound_4} yields
        \begin{equation}
            \label{Lower_Bound_5}
            \begin{aligned}[b]
                &\int_i^{i+1}r^{-2}\partial_t u v^{-1}\partial_x v \,\mathrm{d}x
                \\[1mm]\leq &\,\frac{\mathrm{d}}{\mathrm{d}t}\int_i^{i+1}\left(r^{-2}uv^{-1}\partial_x v-\frac{1}{2}\nu^{-1}r^{-4}u^2\right) \,\mathrm{d}x
                +C(T)\left(1+\int_0^K v^{-1}\left[\partial_x \left(r^2 u\right)\right]^2\,\mathrm{d}x\right)
                \\[1mm]&+C\int_i^{i+1}v^{-2}\left(\partial_x v\right)^2\,\mathrm{d}x
                +\frac{1}{2} \int_i^{i+1} a \gamma v^{-2-\gamma}\left(\partial_x v\right)^2\,\mathrm{d}x
                +C\int_i^{i+1}v^{-\gamma}u^2\,\mathrm{d}x.
            \end{aligned}
        \end{equation}
        Denote the initial term by
        $$\mathcal{I}_{0,i}:=\int_i^{i+1}\left[\frac{\nu}{2}\left(v_K^0\right)^{-2}(\partial_x v_K^0)^2-\left(r_K^0\right)^{-2}u_K^0\left(v_K^0\right)^{-1}\partial_x v_K^0+\frac{1}{2}\nu^{-1}\left(r_K^0\right)^{-4}\left(u_K^0\right)^2\right] \,\mathrm{d}x.$$
        Substituting \eqref{Lower_Bound_2} and \eqref{Lower_Bound_5} into \eqref{Lower_Bound_1}, integrating the resulting inequality with respect to time over $(0,t)$, and applying Lemma \ref{Basic_energy_lemma}, we obtain
        \begin{equation}
            \label{Lower_Bound_6}
            \begin{aligned}[b]
                &\frac{\nu}{2}\int_i^{i+1}v^{-2}(\partial_x v)^2\,\mathrm{d}x+\frac{a\gamma}{2}\int_0^t\int_i^{i+1}v^{-\gamma-2}(\partial_x v)^2\,\mathrm{d}x\mathrm{d}s
                \\[1mm] \leq&\, C(T)\left(1+\int_0^t\int_i^{i+1}v^{-2}(\partial_x v)^2\,\mathrm{d}x\mathrm{d}s+\int_0^t\int_i^{i+1}v^{-\gamma}u^2\,\mathrm{d}x\mathrm{d}s\right)+\mathcal{I}_{0,i}
                \\[1mm] &+\int_i^{i+1}\left(r^{-2}uv^{-1}\partial_x v-\frac{1}{2}\nu^{-1}r^{-4}u^2\right) \,\mathrm{d}x
                \\[1mm] \leq&\,C(T)\left(1+\int_0^t\int_i^{i+1}v^{-2}(\partial_x v)^2\,\mathrm{d}x\mathrm{d}s+\int_0^t \max_{i\leq x\leq i+1}v^{-\gamma}\,\mathrm{d}s\right)+\frac{\nu}{4}\int_i^{i+1}v^{-2}(\partial_x v)^2\,\mathrm{d}x
                +\mathcal{I}_{0,i}.
            \end{aligned}
        \end{equation}
        By the construction of the approximate initial data and Young's inequality, we have
        \begin{equation}
            \label{Lower_Bound_7}
            \mathcal{I}_{0,i}\leq C\left(E_0+\left\|r_0^2\partial_x v_0\right\|^2\right).
        \end{equation}
        We next control the term $\int_0^t \max_{i\leq x\leq i+1}v^{-\gamma}\,\mathrm{d}s$ on the right-hand side of \eqref{Lower_Bound_6}.
        
        For any $x\in (i,i+1)$, we have
        $$v(x,t)^{-\gamma}=v(c_i(t),t)^{-\gamma}-\gamma\int_{c_i(t)}^{x} v(y,t)^{-\gamma-1}\partial_y v(y,t)\,\mathrm{d}y.$$
        Hence, by Lemma \ref{Local_energy_lemma} and Young's inequality,
        \begin{equation}
            \label{Lower_Bound_8}
            \begin{aligned}[b]
                \max_{i\leq x\leq i+1}v^{-\gamma}\leq&\, C+C\int_i^{i+1}v^{-1-\gamma}|\partial_x v|\,\mathrm{d}x
                \\[1mm]\leq&\,C+\varepsilon\int_i^{i+1}v^{-2-\gamma}\left(\partial_x v\right)^2\,\mathrm{d}x+C_{\varepsilon}\int_i^{i+1}v^{-\gamma}\,\mathrm{d}x
                \\[1mm]\leq&\,C+\varepsilon\int_i^{i+1}v^{-2-\gamma}\left(\partial_x v\right)^2\,\mathrm{d}x+C_{\varepsilon} \left(\max_{i\leq x\leq i+1}v^{-\gamma}\right)^{\frac{1}{\gamma}}\int_i^{i+1}v^{1-\gamma}\,\mathrm{d}x
                \\[1mm]\leq&\,C_{\varepsilon}+\varepsilon\int_i^{i+1}v^{-2-\gamma}\left(\partial_x v\right)^2\,\mathrm{d}x+\frac{1}{2}\max_{i\leq x\leq i+1}v^{-\gamma}.
            \end{aligned}
        \end{equation}
        Integrating the above inequality in time over $(0,t)$ yields
        \begin{equation}
            \label{Lower_Bound_9}
            \int_0^t \max_{i\leq x\leq i+1}v^{-\gamma}\,\mathrm{d}s\leq C_{\varepsilon}(T)+
            \varepsilon\int_0^t\int_i^{i+1}v^{-2-\gamma}\left(\partial_x v\right)^2\,\mathrm{d}x\mathrm{d}s.
        \end{equation}
        Substituting \eqref{Lower_Bound_7} and \eqref{Lower_Bound_9} into \eqref{Lower_Bound_6} and choosing $\varepsilon$ sufficiently small, we obtain
        \begin{equation}
            \label{Lower_Bound_10}
            \int_i^{i+1}v^{-2}(\partial_x v)^2\,\mathrm{d}x+\int_0^t\int_i^{i+1}v^{-\gamma-2}(\partial_x v)^2\,\mathrm{d}x\mathrm{d}s
            \leq C(T)\left(1+\int_0^t\int_i^{i+1}v^{-2}(\partial_x v)^2\,\mathrm{d}x\mathrm{d}s\right).
        \end{equation}
        Applying Gronwall's inequality then gives
        \begin{equation}
            \label{Lower_Bound_11}
            \int_i^{i+1}v^{-2}(\partial_x v)^2\,\mathrm{d}x\leq C(T).
        \end{equation}

        For any $x\in (i,i+1)$, by the Newton--Leibniz formula,
        $$v(x,t)^{-\frac{\gamma-1}{2}}=v(c_i(t),t)^{-\frac{\gamma-1}{2}}-\frac{\gamma-1}{2}\int_{c_i(t)}^{x} v(y,t)^{-\frac{\gamma+1}{2}}\partial_y v(y,t)\,\mathrm{d}y.$$
        Applying Lemma \ref{Local_energy_lemma} again and using \eqref{Lower_Bound_11}, we have
        \begin{equation}
            \begin{aligned}[b]
                \max_{i\leq x\leq i+1}v^{-\frac{\gamma-1}{2}}\leq&\, C+C\int_i^{i+1}\left|v^{-\frac{\gamma+1}{2}}\partial_x v\right|\,\mathrm{d}x
                \\[1mm]\leq&\, C+C\int_i^{i+1}v^{1-\gamma}\,\mathrm{d}x+C\int_i^{i+1}v^{-2}\left(\partial_x v\right)^2\,\mathrm{d}x\leq C(T).
            \end{aligned}
        \end{equation}
        Since $\gamma>1$, this implies that there exists a positive constant $\underline{v}$, depending on
        $$a,\ \gamma,\ \nu,\ r_1,\ K_1,\ K_2,\ g_0(0),\ T,\ E_0,\ \left\|r_0^2\partial_x v_0\right\|,$$
        such that
        $$\underline{v} \leq v(x, t), \quad \forall (x,t) \in (i,i+1)\times (0,T).$$
        Because $\underline{v}$ is independent of $i$, the arbitrariness of $i$ implies that the inequality holds for all $(x,t) \in (0,K)\times (0,T)$.
    \end{proof}

    Combining Lemmas \ref{Bounds_g_lemma}--\ref{Bounds_v_lemma2}, we see that $v$ and $g$ admit positive upper and lower bounds on $(0,K)\times (0,T)$ uniform in $K$. From $f=v g^{-2}$, it is immediate that $f$ satisfies
    $\underline{f}\leq f \leq \overline{f}$
    on $(0,K)\times (0,T)$, where $\underline{f}\triangleq\underline{v}\overline{g}^{-2}$ and $\overline{f}\triangleq\overline{v}\underline{g}^{-2}$.
    Using these positive upper and lower bounds together with Lemma \ref{Basic_energy_lemma}, we obtain the following $L^2$ energy estimate:
    \begin{corollary}
        \label{L2_norm_cor}
        There exists a positive constant $C(T)$, independent of $K$, such that
        \begin{equation}
            \label{L2_norm}
            \int_0^K \left[u^2+(v-1)^2+(f-1)^2+(g-1)^2\right] \,\mathrm{d}x \leq C(T).
        \end{equation}
    \end{corollary}

    \subsection{Energy estimates for derivatives}
    In this subsection, we derive energy estimates for the derivatives of the approximate solutions. The basic idea follows Jiang's treatment of the spherically symmetric Navier--Stokes equations in \cite{Jiang}, while the elastic terms require separate control.
    \begin{lemma}
        \label{Higher_energy_lemma}
        There exists a positive constant $C(T)$, independent of $K$, such that
        \begin{equation}
            \label{Higher_energy_ineq1}
            \int_0^K \left[r^4 \left(\partial_x v\right)^2+r^4 \left(\partial_x u\right)^2+\left(\partial_t v\right)^2\right]\,\mathrm{d}x
            +\sup_{x\in (0,K)}\left|r u\right|^2+\int_0^t \int_0^K\left(\partial_t u\right)^2 \,\mathrm{d}x\mathrm{d}s\leq C(T).
        \end{equation}
    \end{lemma}
    \begin{proof}
        First, from
        $$r^2 \partial_x u=\partial_x(r^2 u)-\frac{2}{r}vu,$$
        we obtain
        \begin{equation}
            \label{First_0}
            \begin{aligned}
            \int_0^t\int_0^K r^4 \left(\partial_x u\right)^2\,  \mathrm{d}x\mathrm{d}s
            \leq&\, C(T)\left(1+\int_0^t\int_0^K v^{-1} \left[\partial_x(r^2 u)\right]^2\,  \mathrm{d}x\mathrm{d}s\right)\leq C(T).
        \end{aligned}
        \end{equation}
        Using the boundary condition $u(0,t)=0$, we have
        \begin{equation}
            \label{First_1}
            \int_0^t \sup_{x\in (0,K)} u ^2\,  \mathrm{d}s\leq 2\int_0^t  \int_0^K |u\partial_x u|\,  \mathrm{d}x\mathrm{d}s\leq C\int_0^t  \int_0^K \left[u^2+r^4 \left(\partial_x u\right)^2\right]\,  \mathrm{d}x\mathrm{d}s\leq C(T).
        \end{equation}

        Next, using the structural identities, we compute
        $$r^2\partial_x\left(fg^{-2}\right)+2vr^{-1}\left(fg^{-2}-f^{-1}\right)=r^2 g^{-4}\partial_x v-2r^{-1}(f-g)^2.$$
        Therefore, equation $\eqref{Main_eq}_2$ is equivalent to
        \begin{equation}
            \label{Rewrite_3}
            \partial_t u=a\gamma r^2 v^{-\gamma-1}\partial_x v+r^2g^{-4}\partial_x v-2r^{-1}(f-g)^2+\nu r^2 \partial_x\left[v^{-1}\partial_x \left(r^2 u\right)\right],
        \end{equation}
        which, combined with $\eqref{Main_eq}_1$, yields
        \begin{equation}
            \label{Rewrite_eq2}
            \nu \partial_t(r^2v^{-1}\partial_x v)=\partial_t u-a\gamma r^2 v^{-\gamma-1}\partial_x v-r^2g^{-4}\partial_x v+2r^{-1}(f-g)^2+2\nu r u v^{-1}\partial_x v.
        \end{equation}
        Multiplying \eqref{Rewrite_eq2} by $r^2 v^{-1}\partial_x v$ and integrating with respect to $x$ over $(0,K)$, we obtain
        \begin{equation}
            \label{First_3}
            \begin{aligned}[b]
                &\frac{1}{2}\frac{\mathrm{d}}{\mathrm{d}t}\int_0^K \left[\nu r^4v^{-2}(\partial_x v)^2-2ur^2v^{-1}\partial_x v\right]\, \mathrm{d}x+\int_0^K \left(a\gamma v^{-\gamma-2}+g^{-4} v^{-1}\right)r^4\left(\partial_x v\right)^2\, \mathrm{d}x
                \\[1mm]=&\int_0^K 2rv^{-1}(f-g)^2\partial_x v\, \mathrm{d}x+\int_0^K 2\nu r^3 u v^{-2}\left(\partial_x v\right)^2\, \mathrm{d}x-\int_0^K u \partial_t (r^2 v^{-1}\partial_x v)\, \mathrm{d}x
                \\[1mm]\triangleq&\, J_1+J_2+J_3.
            \end{aligned}
        \end{equation}
        For $J_1$, since $f$ and $g$ have upper bounds independent of $K$, we have
        \begin{equation}
            \label{J_1}
            \begin{aligned}[b]
                J_1\leq&\, \frac{1}{4}\int_0^K a\gamma r^4 v^{-\gamma-2}\left(\partial_x v\right)^2\, \mathrm{d}x+C(T)\int_0^K \left[(f-1)^2+(g-1)^2\right]\,\mathrm{d}x
                \\[1mm]\leq&\, \frac{1}{4}\int_0^K a\gamma r^4 v^{-\gamma-2}\left(\partial_x v\right)^2\, \mathrm{d}x+C(T).
            \end{aligned}
        \end{equation}
        For $J_2$, we have
        \begin{equation}
            \label{J_2}
            \begin{aligned}[b]
                J_2\leq&\, C(T)\left(1+\sup_{x\in(0,K)} u ^2\right)\int_0^K r^4\left(\partial_x v\right)^2\, \mathrm{d}x.
            \end{aligned}
        \end{equation}
        For $J_3$, integrating by parts and using the boundary condition \eqref{Boundary_approx} gives
        \begin{equation}
            \label{J_3}
            \begin{aligned}[b]
                J_3=&-\int_0^K 2ru^2 v^{-1}\partial_x v\, \mathrm{d}x-\int_0^K r^2 u \partial_x ( v^{-1}\partial_t v)\, \mathrm{d}x
                \\[1mm]=&-\int_0^K 2ru^2 v^{-1}\partial_x v\, \mathrm{d}x-\int_0^K r^2 u \partial_x \left[ v^{-1}\partial_x (r^2u)\right]\, \mathrm{d}x
                \\[1mm]=&-\int_0^K 2ru^2 v^{-1}\partial_x v\, \mathrm{d}x+\int_0^K  v^{-1}\left[\partial_x (r^2u)\right]^2\, \mathrm{d}x
                \\[1mm]\leq&\,\frac{1}{4}\int_0^K a\gamma r^4 v^{-\gamma-2}\left(\partial_x v\right)^2\, \mathrm{d}x+C(T)(1+\sup_{x\in (0,K)} u ^2)+\int_0^K  v^{-1}\left[\partial_x (r^2u)\right]^2\, \mathrm{d}x.
            \end{aligned}
        \end{equation}
        Combining \eqref{First_3}--\eqref{J_3}, we deduce
        \begin{equation}
            \label{First_4}
            \begin{aligned}[b]
                &\frac{\mathrm{d}}{\mathrm{d}t}\int_0^K \left[\nu r^4v^{-2}(\partial_x v)^2-2ur^2v^{-1}\partial_x v\right]\, \mathrm{d}x+\int_0^K \left(a\gamma v^{-\gamma-2}+g^{-4} v^{-1}\right)r^4\left(\partial_x v\right)^2\, \mathrm{d}x
                \\[1mm]\leq&\,C(T)\left(1+\sup_{x\in (0,K)} u ^2\right)
                \left(1+\int_0^K r^4\left(\partial_x v\right)^2\, \mathrm{d}x\right)+C\int_0^K  v^{-1}\left[\partial_x (r^2u)\right]^2\, \mathrm{d}x.
            \end{aligned}
        \end{equation}
        Note that
        $$\int_0^K \left[\nu r^4v^{-2}(\partial_x v)^2-2ur^2v^{-1}\partial_x v\right]\, \mathrm{d}x \geq \frac{1}{2}\int_0^K \nu r^4v^{-2}(\partial_x v)^2\, \mathrm{d}x-C(T)\int_0^K u^2 \, \mathrm{d}x,$$
        and the approximate initial data satisfy
        $$\int_0^K \left(r_K^0\right)^4\left(v_K^0\right)^{-2}(\partial_x v_K^0)^2\, \mathrm{d}x\leq C\left(E_0+\left\|r_0^2\partial_x v_0\right\|^2\right).$$
        Integrating \eqref{First_4} in time and controlling $\int_0^t\int_0^K  v^{-1}\left[\partial_x (r^2u)\right]^2\, \mathrm{d}x\mathrm{d}s$ via the viscous dissipation in the basic energy estimate, we get
        \begin{equation}
            \label{First_5}
            \begin{aligned}[b]
                \int_0^K r^4\left(\partial_x v\right)^2\, \mathrm{d}x\leq&\,
                C(T)\left(1+\left\|u_0\right\|^2+\left\|r_0^2 \partial_x v_0\right\|^2\right)
                \\&+C(T)\int_0^t \left(1+\sup_{x\in (0,K)} u ^2\right)
                \left(1+\int_0^K r^4\left(\partial_x v\right)^2 \, \mathrm{d}x\right)\,  \mathrm{d}s.
            \end{aligned}
        \end{equation}
        By Gronwall's inequality and \eqref{First_1}, we conclude that
        \begin{equation}
            \label{First_6}
            \int_0^K r^4\left(\partial_x v\right)^2\, \mathrm{d}x\leq C(T).
        \end{equation}

        Next, multiplying equation \eqref{Rewrite_3} by $\partial_t u$ and integrating over $(0,K)$, and using \eqref{First_6} together with
        $$
        \begin{aligned}
            &\nu\int_0^K r^2\partial_x\left[v^{-1}\partial_x\left(r^2 u\right)\right]\partial_t u \,\mathrm{d}x
            \\[1mm]=&\,\nu \int_0^K \partial_t\left(r^2 u\right)\partial_x\left[v^{-1}\partial_x\left(r^2 u\right)\right] \,\mathrm{d}x-2\nu \int_0^K ru^2 \partial_x\left[v^{-1}\partial_x\left(r^2 u\right)\right]\,\mathrm{d}x
            \\[1mm]=&-\nu \int_0^K \partial_t\partial_x\left(r^2 u\right)v^{-1}\partial_x\left(r^2 u\right) \,\mathrm{d}x+2\nu \int_0^K \partial_x\left(ru^2\right) v^{-1}\partial_x\left(r^2 u\right)\,\mathrm{d}x
            \\[1mm]=&-\frac{\nu}{2}\frac{\mathrm{d}}{\mathrm{d}t}\int_0^K v^{-1}\left[\partial_x(r^2 u)\right]^2\, \mathrm{d}x-\frac{\nu}{2}\int_0^K v^{-2}\partial_t v\left[\partial_x(r^2 u)\right]^2\, \mathrm{d}x
            +2\nu \int_0^K \partial_x\left(ru^2\right) v^{-1}\partial_x\left(r^2 u\right)\,\mathrm{d}x,
        \end{aligned}
        $$
        we obtain
        \begin{equation}
            \label{First_7}
            \begin{aligned}[b]
                &\frac{\nu}{2}\frac{\mathrm{d}}{\mathrm{d}t}\int_0^K v^{-1}\left[\partial_x(r^2 u)\right]^2\, \mathrm{d}x+\int_0^K (\partial_t u)^2 \,  \mathrm{d}x
                \\[1mm]=&-\frac{\nu}{2}\int_0^K v^{-2}\left[\partial_x(r^2 u)\right]^3\,  \mathrm{d}x
                +2\nu\int_0^K v^{-1}\partial_x(r^2 u)\partial_x(r u^2)\,  \mathrm{d}x
                \\[1mm]&+\int_0^K \left[a\gamma r^2 v^{-\gamma-1}\partial_x v+r^2g^{-4}\partial_x v-2r^{-1}(f-g)^2\right]\partial_t u \,  \mathrm{d}x
                \\[1mm]\leq&\, \frac{1}{4}\int_0^K (\partial_t u)^2 \,  \mathrm{d}x
                +C(T) \sup_{x\in (0,K)}\left|v^{-1}\partial_x(r^2 u)\right|\int_0^K \left[u^2+r^4(\partial_x u)^2\right]\,  \mathrm{d}x+C(T).
            \end{aligned}
        \end{equation}
        By the one-dimensional Sobolev embedding inequality on $(0,K)$,
        we have
        $$\sup_{x\in (0,K)}h^2\leq K^{-1}\left\|h\right\|_{L^{2}(0,K)}^2+2\left\|h\right\|_{L^2(0,K)}\left\|\partial_x h\right\|_{L^2(0,K)}.$$
        Together this inequality with \eqref{First_6} and
        $$\partial_x\left[v^{-1}\partial_x(r^2 u)\right]=\nu^{-1}r^{-2}\left[\partial_t u-a\gamma r^2 v^{-\gamma-1}\partial_x v-r^2g^{-4}\partial_x v+2r^{-1}(f-g)^2\right],$$
        we obtain
        \begin{equation}
            \label{First_8}
            \begin{aligned}[b]
                \sup_{x\in (0,K)}\left|v^{-1}\partial_x(r^2 u)\right|^2\leq&\, C
                \left(\int_0^K \left[v^{-1}\partial_x(r^2 u)\right]^2\,\mathrm{d}x+\int_0^K \left(\partial_x\left[v^{-1}\partial_x\left(r^2 u\right)\right]\right)^2\,\mathrm{d}x\right)
                \\[1mm]\leq&\, C(T)\int_0^K\left[\left(\partial_x(r^2 u)\right)^2+r^4 \left(\partial_x v\right)^2+\left(\partial_t u\right)^2+\left(f-1\right)^2+\left(g-1\right)^2\right]\,\mathrm{d}x
                \\[1mm]\leq&\, C(T)\left(1+\int_0^K \left[\partial_x(r^2 u)\right]^2\,\mathrm{d}x+\int_0^K \left(\partial_t u\right)^2\,\mathrm{d}x\right).
            \end{aligned}
        \end{equation}
        Combining \eqref{First_7} and \eqref{First_8} yields
        $$
            \begin{aligned}
                &\frac{\nu}{2}\frac{\mathrm{d}}{\mathrm{d}t}\int_0^K v^{-1}\left[\partial_x(r^2 u)\right]^2\, \mathrm{d}x+\frac{3}{4}\int_0^K (\partial_t u)^2 \,  \mathrm{d}x
                \\[1mm]\leq&\,C(T)
                \left(1+\int_0^K r^4(\partial_x u)^2\,  \mathrm{d}x+\int_0^K \left(\partial_t u\right)^2\,\mathrm{d}x\right)^{\frac{1}{2}}
                \left(1+\int_0^K \left[\partial_x(r^2 u)\right]^2\,\mathrm{d}x\right)
                \\[1mm]\leq&\, \frac{1}{4}\int_0^K (\partial_t u)^2 \,  \mathrm{d}x
                +C(T)\int_0^K r^4(\partial_x u)^2\,  \mathrm{d}x \int_0^K v^{-1}\left[\partial_x(r^2 u)\right]^2\,\mathrm{d}x+C(T).
            \end{aligned}
        $$
        Applying Gronwall's inequality together with \eqref{First_0} and the construction of the approximate initial data, we obtain
        \begin{equation}
            \label{First_9}
            \int_0^K r^4 \left(\partial_x u\right)^2\,  \mathrm{d}x+\int_0^t\int_0^K (\partial_t u)^2\, \mathrm{d}x\mathrm{d}s\leq C(T).
        \end{equation}
        From $\partial_t v=\partial_x (r^2 u)$ and \eqref{First_9}, it follows that
        $$\int_0^K \left(\partial_t v\right)^2\,  \mathrm{d}x\leq C(T).$$

        Finally, using the boundary condition $u(0,t)=0$, H\"older's inequality, and \eqref{First_9}, we have
        \begin{equation}
            \label{Infty_ru}
            \begin{aligned}[b]
                (ru)^2(x,t) &= \int_0^x \partial_y\left(r^2 u^2\right) \,\mathrm{d}y
                \\[1mm]&=2 \int_0^x ru \left(vr^{-2}u+r\partial_y u\right) \, \mathrm{d}y
                \\[1mm]&\leq C(T)\int_0^K \left[u^2+r^4 \left(\partial_y u\right)^2\right]\,\mathrm{d}y\leq C(T),
            \end{aligned}
        \end{equation}
        and therefore
        $$ \sup_{x\in (0,K)} \left|r u\right|^2\leq C(T). $$
    \end{proof}
    \begin{lemma}
        \label{Higher_energy_lemma2}
        There exists a positive constant $C(T)$ such that
        $$\int_0^K\left[\left(\partial_t u\right)^2+r^8 \left(\partial_x^2 u\right)^2 +r^4\left(\partial_x \partial_t v\right)^2\right]\,\mathrm{d}x+\int_0^{t}\int_0^K r^4 \left(\partial_x \partial_t u\right)^2\, \mathrm{d}x\mathrm{d}s\leq C(T).$$
    \end{lemma}
    \begin{proof}
        Using equation $\eqref{Main_eq}_2$, inequality \eqref{First_8}, and Lemma \ref{Higher_energy_lemma}, we obtain
        \begin{equation}
            \label{Second_1}
            \begin{aligned}[b]
                &\int_0^{t}\int_0^K \left[r^2\partial_x^2 (r^2 u)\right]^2\, \mathrm{d}x\mathrm{d}s
                \\[1mm]\leq &\, C(T)\int_0^{t}\int_0^K \left(\left(\partial_t u\right)^2+\left[\partial_x (r^2 u)r^2 \partial_x v\right]^2+r^4 \left(\partial_x v\right)^2+(f-1)^2+(g-1)^2\right)\, \mathrm{d}x\mathrm{d}s
                \\[1mm]\leq &\, C(T) \left(1+\int_0^t  \sup_{x\in (0,K)}\left|\partial_x\left(r^2 u\right)\right|^2\,\mathrm{d}s\right)
                \\[1mm]\leq &\, C(T) \left(1+\int_0^t \int_0^K \left[\partial_x\left(r^2 u\right)\right]^2\,\mathrm{d}x\mathrm{d}s\right)\leq C(T).
            \end{aligned}
        \end{equation}

        Differentiating $\eqref{Main_eq}_2$ with respect to $t$ yields
        \begin{equation}
            \label{Dt_Main_eq2}
            \begin{aligned}[b]
                \partial_t^2 u=&\,r^2 \partial_x \partial_t \left[\nu v^{-1}\partial_x(r^2 u)\right]+r^2 \partial_x\partial_t \left(-a v^{-\gamma}+fg^{-2}\right)
                \\[1mm]&+2ru\partial_x\left[\nu v^{-1}\partial_x(r^2 u)\right]
                +2ru\partial_x(-a v^{-\gamma}+fg^{-2})+2\partial_t \left[vr^{-1}\left(fg^{-2}-f^{-1}\right)\right]
                \\[1mm]\triangleq &\, r^2 \partial_x \partial_t \left[\nu v^{-1}\partial_x(r^2 u)\right]+r^2 \partial_x\partial_t \left(-a v^{-\gamma}+fg^{-2}\right)+\mathcal{M}.
            \end{aligned}
        \end{equation}
        By Lemma \ref{Higher_energy_lemma}, inequalities \eqref{First_8} and \eqref{Second_1}, and system \eqref{Main_eq}, the term $\mathcal{M}$ satisfies
        \begin{equation}
            \label{Second_2}
            \begin{aligned}[b]
                & \int_0^{t}\int_0^K \mathcal{M}^2 \, \mathrm{d}x\mathrm{d}s
                \\[1mm]\leq &
                \,C(T)\int_0^{t}\sup_{x\in (0,K)}\left|ru\right|^2
                \int_0^K \left(\left[\partial_x^2 (r^2 u)\right]^2+\left(\partial_x v\right)^2\left[\partial_x\left(r^2 u\right)\right]^2+\left(\partial_x v\right)^2+\left(f-g\right)^2\right)\, \mathrm{d}x\mathrm{d}s
                \\[1mm]&+C(T)\int_0^{t}\int_0^K\left[\left(\partial_t v\right)^2+\left(\partial_t r\right)^2+\left(\partial_t f\right)^2+\left(\partial_t g\right)^2\right]\, \mathrm{d}x\mathrm{d}s
                \leq C(T).
            \end{aligned}
        \end{equation}
        Multiplying \eqref{Dt_Main_eq2} by $\partial_t u$ and integrating over $(0,K)$, we get
        \begin{equation}
            \label{Dt_Energy}
            \begin{aligned}[b]
                \frac{1}{2}\frac{\mathrm{d}}{\mathrm{d}t}\int_0^K\left(\partial_t u\right)^2 \,\mathrm{d}x
                =&\int_0^K r^2 \partial_x \partial_t \left[\nu v^{-1}\partial_x(r^2 u)\right]\partial_t u\, \mathrm{d}x + \int_0^K r^2 \partial_x\partial_t \left(-a v^{-\gamma}+fg^{-2}\right)\partial_t u\, \mathrm{d}x
                \\[1mm]&+\int_0^K \mathcal{M}\partial_t u\, \mathrm{d}x
                \\[1mm]\triangleq&\, J_4+J_5+J_6.
            \end{aligned}
        \end{equation}
        For $J_4$ and $J_5$, integrating by parts yields
        \begin{equation}
            \label{J_4}
            \begin{aligned}[b]
                J_4=&-\int_0^K \partial_t \left[\nu v^{-1}\partial_x(r^2 u)\right]\partial_x \left(r^2 \partial_t u\right)\, \mathrm{d}x
                \\[1mm]=&-\nu\int_0^K \left(2r^{-1}v\partial_t u+r^2 \partial_x\partial_t u\right)
                \\[1mm]&\times \left[\partial_t(v^{-1})\partial_x(r^2 u)+2r^{-2}u^2+4rv^{-1}u\partial_x u+2r^{-1}\partial_t u+v^{-1}r^2 \partial_x\partial_t u \right]\, \mathrm{d}x
                \\[1mm]\leq& -\frac{3}{4}\nu\int_0^K  v^{-1}r^4\left(\partial_x\partial_t u\right)^2\,\mathrm{d}x
                +C(T)\left(1+\int_0^K \left(\partial_t u\right)^2\,\mathrm{d}x+\sup_{x\in (0,K)}\left|\partial_x\left(r^2 u\right)\right|^2\right)
            \end{aligned}
        \end{equation}
        and
        \begin{equation}
            \label{J_5}
            \begin{aligned}[b]
                J_5=&-\int_0^K \partial_t \left(-a v^{-\gamma}+fg^{-2}\right)\partial_x\left(r^2 \partial_t u\right)\, \mathrm{d}x
                \\[1mm]\leq &\,\frac{\nu}{2} \int_0^K  v^{-1}r^4\left(\partial_x\partial_t u\right)^2\,\mathrm{d}x +C(T)\left(1+\int_0^K \left(\partial_t u\right)^2\,\mathrm{d}x\right).
            \end{aligned}
        \end{equation}
        For $J_6$, Cauchy's inequality directly gives
        \begin{equation}
            \label{J_6}
            J_6\leq C\int_0^K \left[\mathcal{M}^2+\left(\partial_t u\right)^2\right]\,\mathrm{d}x.
        \end{equation}
        Using $\eqref{Main_eq}_2$ and the construction of approximate initial data, it is easy to verify that 
        $$\int_0^K\left(\partial_t u(0)\right)^2\,\mathrm{d}x\leq C.$$
        Combining \eqref{J_4}--\eqref{J_6}, integrating \eqref{Dt_Energy} in time, and applying \eqref{First_8}, \eqref{Second_2}, and Lemma \ref{Higher_energy_lemma}, we obtain
        \begin{equation}
            \label{Second_3}
            \int_0^K\left(\partial_t u\right)^2\,\mathrm{d}x+\int_0^{t}\int_0^K r^4\left( \partial_x\partial_t u\right)^2\,\mathrm{d}x\mathrm{d}s\leq C(T).
        \end{equation}
        Using \eqref{Second_3} and $\eqref{Main_eq}_2$, we deduce
        \begin{equation}
            \label{Second_4}
            \int_0^K r^8 \left(\partial_x^2 u\right)^2 \,\mathrm{d}x \leq C(T).
        \end{equation}
        Finally, from \eqref{Second_4}, $\eqref{Main_eq}_1$, Lemma \ref{Higher_energy_lemma}, and the identity
        $$
        r^2\partial_x\partial_t v=r^4\partial_x^2u+4rv\partial_xu+2ru\partial_xv-2r^{-2}v^2u,
        $$
        we obtain
        \begin{equation}
            \label{Second_5}
            \int_0^K r^4\left(\partial_x \partial_t v\right)^2\,\mathrm{d}x\leq C(T).
        \end{equation}
    \end{proof}

    \section{Proof of the main theorem}
    \label{Sec_proof}
    We now prove Theorem \ref{Main_theorem} using the estimates for the approximate solutions established in Section \ref{Sec_approx_estimate}. 
    The proof follows the approximation and compactness strategy in Section 4 of Jiang in \cite{Jiang}. Only the coupling between $f$ and $g$ requires additional care, so we omit other details. 

        \medskip
        \noindent\textbf{Existence.}\enspace
        For any fixed $K$ and $T$, the \textit{a priori} estimates in Section \ref{Sec_approx_estimate} ensure that the approximate solution $(v_K,u_K,f_K,g_K)$ can be extended to $[0,T]$.
        For any $L\in \mathbb{Z}^+$ and $K\geq 2L$, Lemmas \ref{Higher_energy_lemma} and \ref{Higher_energy_lemma2} imply that
        $$(v_K,u_K) \in L^\infty(0,T;H^1\times H^2(0,L)), \quad (\partial_t v_K,\partial_t u_K) \in L^\infty(0,T;L^2(0,L)),$$
        uniformly in $K$.
        Hence, by compact embeddings and a diagonal argument, there exists a subsequence along which $v_K,u_K,\partial_xu_K$ converge locally uniformly, and by \eqref{eq_r} and \eqref{Structure}, $r_K,\partial_xr_K,f_K,g_K$ also converge locally uniformly. Denote the limit by $(v, u, f, g)$, it is straightforward to verify that $(v, u, f, g)$ satisfies system \eqref{Main_eq} in the weak sense. The positive upper and lower bounds for $v$, $f$, and $g$ are preserved by locally uniform convergence, while the energy estimates for $(v, u, f, g)$ are inherited from those of the approximate solutions by weak lower semicontinuity.

        From \eqref{L2_norm}, \eqref{Higher_energy_ineq1}, and \eqref{Structure}, we have
        $$\left\|(v-1, u, f-1, g-1)\right\|+\left\|r^2\left(\partial_x v,\partial_x u, \partial_x f, \partial_x g\right)\right\|\leq C(T).$$
        By the monotonicity of $r$ and H\"older's inequality,
        $$
        \begin{aligned}
            &|(v-1, u, f-1, g-1)(x,t)|^2
            \\\leq\,& \frac{2}{r^2(x,t)}\left[\int_x^{\infty} |(v-1, u, f-1, g-1)(y,t)|^2\,\mathrm{d}y \int_x^{\infty} r^4(y,t)|\left(\partial_x v,\partial_x u, \partial_x f, \partial_x g\right)(y,t)|^2\,\mathrm{d}y\right]^{\frac{1}{2}}
            \\[1mm]\leq&\, C(T)r^{-2}(x,t).
        \end{aligned}
        $$
        Combining this with \eqref{Estimate_r2} yields the uniform far-field convergence of $(v, u, f, g)$ on $[0,T]$.

        \medskip
        \noindent\textbf{Uniqueness.}\enspace
        Let $(v, u, f, g)$ and $(\tilde{v}, \tilde{u}, \tilde{f}, \tilde{g})$ be two solutions corresponding to the same initial data, with Eulerian radial coordinates $r$ and $\tilde{r}$, respectively. Set
        $(v_d, u_d, f_d, g_d)=(v-\tilde{v}, u-\tilde{u}, f-\tilde{f}, g-\tilde{g})$ and $h=(r^2-\tilde{r}^2)/\tilde{r}^2$. From \eqref{eq_r} and the positive upper and lower bounds of $v$ and $\tilde{v}$, we have
        $$|h(x,t)|\le C(T)(1+x)^{-1}\left|\int_0^x v_d(y,t)\,\mathrm dy\right|.$$
        Applying Hardy's inequality and \eqref{Structure} gives
        \begin{equation}
            \label{Difference_estimate1}
            \left\|h\right\|+\left\|h\right\|_{L^{\infty}}+\left\|g_d\right\|+\left\|f_d\right\|
            \le C(T)\left\|v_d\right\|.
        \end{equation}
        From system \eqref{Main_eq}, the difference satisfies
        $$\partial_t v_d=\partial_x \left(r^2u_d\right)+\partial_x\left(h\tilde{r}^2\tilde{u}\right),$$
        and
        $$
        \begin{aligned}
            &\partial_t u_d=h\left[\partial_t \tilde{u}-2\tilde{r}^{-1}\left(\tilde{f}^2-\tilde{g}^2\right)\right]+2r^{-1}\left(f^2-g^2\right)-2\tilde{r}^{-1}\left(\tilde{f}^2-\tilde{g}^2\right)
            \\[1mm]&+r^2\partial_x\left[\nu v^{-1}\partial_x \left(r^2 u_d\right)+\nu v^{-1}\partial_x\left(h\tilde{r}^2\tilde{u}\right)+\nu(v^{-1}-\tilde{v}^{-1})\partial_x\left(\tilde{r}^2\tilde{u}\right)-a\left(v^{-\gamma}-\tilde{v}^{-\gamma}\right)+vg^{-4}-\tilde{v}\tilde{g}^{-4}\right].
        \end{aligned}
        $$
        Performing standard $L^2$ energy estimates on this difference system and using \eqref{Difference_estimate1} along with the bounds satisfied by $(v, u, f, g)$ and $(\tilde{v}, \tilde{u}, \tilde{f}, \tilde{g})$, we obtain
        $$\frac{\mathrm d}{\mathrm dt}\left\|(v_d,u_d)\right\|^2+C(T)\left\|\partial_x\left(r^2u_d\right)\right\|^2
        \leq C(T)\left\|(v_d,u_d)\right\|^2.$$
        Since the initial differences vanish, Gronwall's inequality implies $v_d=u_d=0$, i.e., $v=\tilde{v}$ and $u=\tilde{u}$. By \eqref{Structure}, it follows that $f=\tilde{f}$ and $g=\tilde{g}$.

        \medskip
        \noindent\textbf{Regularity.}\enspace
        Fix any $L,T>0$. By the positive upper and lower bounds of $v$ and \eqref{eq_r}, equation $\eqref{Main_eq}_2$ is uniformly parabolic on $[0,2L]\times[0,T]$, and its coefficients and source terms are smooth functions of $r,v,f,g,\partial_xv$. If $\partial_xv$ has $C^{\alpha,\frac{\alpha}{2}}$ regularity on this domain, then by \eqref{eq_r} and \eqref{Structure} all coefficients and source terms are $C^{\alpha,\frac{\alpha}{2}}$, and standard Schauder estimates yield $u\in C^{2+\alpha,1+\frac{\alpha}{2}}([0,L]\times[0,T])$. Combining this with $\partial_t v=\partial_x(r^2u)$ and the structural relations \eqref{Structure}, we obtain
        $$v, f, \partial_t v\in C^{1+\alpha,\frac{1+\alpha}{2}}([0,L]\times[0,T]), \quad u, g \in C^{2+\alpha,1+\frac{\alpha}{2}}([0,L]\times[0,T]).$$
        By the arbitrariness of $L$ and $T$, this establishes the desired local H\"older regularity.

        It remains only to verify the H\"older continuity of $\partial_xv$.
        Define $q=\nu v^{-1}\partial_x v-r^{-2}u$, its initial value $q_0=\nu v_0^{-1}\partial_x v_0-r_0^{-2}u_0$ belongs to $C^\alpha([0,2L])$, and $q$ satisfies the evolution equation
        \begin{equation}
            \label{Holder_estimate1}
            \partial_t q+\nu^{-1}\left(a\gamma v^{-\gamma}+vg^{-4}\right)\bigl(q+r^{-2}u\bigr)
            =2r^{-3}\left[(f-g)^2+u^2\right].
        \end{equation}
        Integrating \eqref{Holder_estimate1} in time shows that $q$ is bounded, and hence $\partial_xv=\nu^{-1}v(q+r^{-2}u)$ is bounded.
        Together with \eqref{Structure} and the established bounds on the solution, this implies that $v, r, f, g, u$ are Lipschitz continuous in space.
        Taking spatial differences in \eqref{Holder_estimate1} and applying Gronwall's inequality gives
        $$
            \sup_{0\leq t\leq T}|q(x,t)-q(y,t)|\leq C(L,T)|x-y|^\alpha.
        $$
        Moreover, \eqref{Holder_estimate1} shows that $\partial_t q$ is bounded.
        Since $\partial_t v\in L^\infty(0,T;H^1(0,2L))$ and $\partial_t r=u$ is bounded,
        $q,v,r$ are Lipschitz continuous in time, while $\partial_t u\in L^2(0,T;H^1(0,2L))$ implies
        $$\|u(\cdot,t)-u(\cdot,s)\|_{L^\infty(0,2L)}\leq C(L,T)|t-s|^{\frac{1}{2}}.$$
        Substituting these into $\partial_x v=\nu^{-1}v(q+r^{-2}u)$ yields
        $\partial_x v\in C^{\alpha,\frac{1}{2}}([0,2L]\times[0,T])$. Since $\alpha\in(0,1)$, this regularity is sufficient to justify the preceding Schauder argument.

    \appendix
    \section{Intrinsic structure of the deformation tensor}
    \label{Sec_Appendix}
    The following lemma establishes the intrinsic structure of system \eqref{Main_eq} in Lagrangian coordinates.
    \begin{lemma}
        \label{La_structure_lemma}
        For system \eqref{Main_eq}, if the following relations hold at the initial time, then they hold identically for all time:
        \begin{equation}
            \label{La_structure}
            (1) \quad f g^2 = v; \qquad (2) \quad \partial_x g = \left(v-g^3\right)g r^{-3}.
        \end{equation}
    \end{lemma}
    \begin{proof}
        For (1) in \eqref{La_structure}, using equations $\eqref{Main_eq}_1$, $\eqref{Main_eq}_3$, and $\eqref{Main_eq}_4$, we compute
        \begin{equation}
            \label{Conserved_law1}
            \begin{aligned}[b]
                \partial_t\left(v^{-1}fg^2\right)=&\,v^{-1}g^2\partial_t f+2v^{-1}fg\partial_t g- v^{-2}fg^2\partial_t v
                \\[1mm]=&\,v^{-2}fg^2r^2\partial_x u+2v^{-1}fg^2r^{-1}u-v^{-2}fg^2\partial_x\left(r^2 u\right)
                \\[1mm]=&\,0.
            \end{aligned}
        \end{equation}
        Hence, if (1) holds initially, it holds for all time.

        For (2) in \eqref{La_structure}, we similarly compute the evolution equation for $\partial_x g-\left(v-g^3\right)g r^{-3}$:
        \begin{equation}
            \label{Conserved_law2}
            \begin{aligned}[b]
                \partial_t \left[\partial_x g-\left(v-g^3\right)g r^{-3}\right]=&\,\partial_t \partial_x g -g r^{-3}\partial_t v-\left(v-4g^3\right)r^{-3}\partial_t g+3\left(v-g^3\right)g r^{-4}\partial_t r
                \\[1mm]=&\,\partial_x\left(gr^{-1}u\right)- g r^{-3} \partial_x \left(r^2 u\right)-\left(v-4g^3\right)g r^{-4}u+3\left(v-g^3\right)g r^{-4} u
                \\[1mm]=&\,r^{-1} u\left[\partial_x g-\left(v-g^3\right)g r^{-3}\right].
            \end{aligned}
        \end{equation}
        Solving this ordinary differential equation gives
        $$\left[\partial_x g-\left(v-g^3\right)g r^{-3}\right](x,t)=\left[\partial_x g_0-\left(v_0-g_0^3\right)g_0 r_0^{-3}\right](x)\exp\left(\int_0^t r^{-1}u(x,s)\,\mathrm{d}s\right).$$
        Therefore, if the initial data satisfy
        $$\partial_x g_0=(v_0-g_0^3)g_0 r_0^{-3},$$
        then it holds identically that
        $$\partial_x g = (v-g^3)g r^{-3}.$$
    \end{proof}
    Based on Lemma \ref{La_structure_lemma}, we further obtain the following result.
    \begin{lemma}
        \label{La_structure_lemma2}
        Given $g_0(0)>0$, for system \eqref{Main_eq}, if the initial data satisfy
        $$g_0(x)=g_0(0)\left[\frac{\left(r_1^3+3\int_0^x v_0(y)\,\mathrm{d}y\right)}{r_1^3+3g_0(0)^3x}\right]^{\frac{1}{3}},$$
        then for all time,
        $$g(x,t)=g_0(0)\left[\frac{\left(r_1^3+3\int_0^x v(y,t)\,\mathrm{d}y\right)}{r_1^3+3g_0(0)^3x}\right]^{\frac{1}{3}}.$$
    \end{lemma}
    \begin{proof}
        By Lemma \ref{La_structure_lemma} and the initial condition, we have
        $\partial_x g = (v-g^3)g r^{-3}$.
        This is a standard Bernoulli equation. Introducing the change of variable $w = g^{-3}$, we obtain
        \begin{equation}
            \label{eq_w_linear}
            \partial_x w + 3vr^{-3} w = 3r^{-3}.
        \end{equation}
        Multiplying both sides of \eqref{eq_w_linear} by $r^3$ and using $\partial_x r^3=3v$ gives
        $\partial_x (r^3 w) = 3$.
        Integrating this equation with respect to the mass coordinate over $(0, x)$ and substituting back $w = g^{-3}$, we find
        $$r(x, t)^3g(x, t)^{-3} - r(0, t)^3g(0, t)^{-3} = 3x.$$
        At the left boundary $x=0$, it follows from $\eqref{Main_eq}_4$ and $u(0,t)=0$ that $\partial_t g(0, t)=0$, and hence
        $g(0, t)=g_0(0)$.
        Combining this with $r(0, t)=r_1$ and rearranging yields
        \begin{equation}
            \label{eq_g}
            g(x, t)^3=\frac{g_0(0)^3r(x, t)^3}{r_1^3+3g_0(0)^3x}=g_0(0)^3\,\frac{r_1^3+3\int_0^x v(y,t)\,\mathrm{d}y}{r_1^3+3g_0(0)^3x}.
        \end{equation}
    \end{proof}

    For convenience in future research, we also present the corresponding structures in Eulerian coordinates.
    \begin{lemma}
        \label{Eu_structure_lemma}
        For system \eqref{Symmetric_equation}, if the following relations hold at the initial time, then they hold identically for all time:
        \begin{equation}
            \label{Eu_structure}
            (1) \quad\rho f g^2 =1; \quad (2) \quad \partial_r g=\left(1-\rho g^3\right)g r^{-1}.
        \end{equation}
    \end{lemma}
    \begin{proof}
        For (1) in \eqref{Eu_structure}, we compute the material derivative of $\rho f g^2$:
        \begin{equation}
            \label{Euler_conserved_law1}
            \begin{aligned}[b]
                \partial_t \left(\rho f g^2\right)+u\partial_r \left(\rho f g^2\right)
                =&\,fg^2\left(\partial_t \rho+u\partial_r \rho\right)+\rho g^2 \left(\partial_t f+u\partial_r f\right)+2\rho f g\left(\partial_t g+u\partial_r g\right)
                \\[1mm]=&\,-f g^2\left(\rho \partial_r u+2r^{-1}\rho u\right)+\rho g^2 f\partial_r u+2\rho f g^2 u r^{-1}
                \\[1mm]=&\,0.
            \end{aligned}
        \end{equation}
        Define the characteristic curve by
        \begin{equation}
            \label{Partical_path}
            \left\{
            \begin{aligned}
                \frac{\mathrm{d}}{\mathrm{d}t}R(t;r)=&u(R(t;r),t),
                \\R(0;r)=&r.
            \end{aligned}\right.
        \end{equation}
        Then, along the characteristic curve, we have
        $$\rho f g^2 \left(R(t;r),t\right)=\rho_0 f_0 g_0^2(r).$$
        Hence, if $\rho f g^2 = 1$ initially, then $\rho f g^2 = 1$ for all time.

        For (2) in \eqref{Eu_structure}, we similarly compute the material derivative of $\partial_r g-\left(1-\rho g^3\right)g r^{-1}$:
        \begin{equation}
            \label{Euler_conserved_law2}
            \begin{aligned}[b]
                &\partial_t \left[\partial_r g-\left(1-\rho g^3\right)g r^{-1}\right]
                +u\partial_r\left[\partial_r g-\left(1-\rho g^3\right)g r^{-1}\right]
                \\[1mm]=&\,\partial_r\left(\partial_t g+u\partial_r g\right)-\partial_r u\partial_r g-\left(1-4\rho g^3\right)r^{-1}\left(\partial_t g+u\partial_r g\right)+g^4 r^{-1}\left(\partial_t \rho+u\partial_r \rho\right)
                \\[1mm]&+r^{-2}u\left(g-\rho g^4\right)
                \\[1mm]=&\,\partial_r\left(gur^{-1}\right)-\partial_r u \partial_r g-\left(1-4\rho g^3\right)gur^{-2}-g^4 r^{-1}\left(2\rho u r^{-1}+\rho \partial_r u\right)+ur^{-2}\left(1-\rho g^3\right)g
                \\[1mm]=&\left(ur^{-1}-\partial_r u\right)\partial_r g+gr^{-1}\partial_r u-gur^{-2}-\rho g^4 r^{-1}\partial_r u+\rho r^{-2}g^{4}u
                \\[1mm]=&\left(ur^{-1}-\partial_r u\right)\left[\partial_r g-\left(1-\rho g^3\right)g r^{-1}\right].
            \end{aligned}
        \end{equation}
        With $h= \partial_r g-\left(1-\rho g^3\right)g r^{-1}$, the above equation becomes
        \begin{equation}
            \label{Euler_conserved_law2_2}
            \partial_t h+u \partial_r h=\left(u r^{-1}-\partial_r u\right)h.
        \end{equation}
        Solving for $h$ along the characteristic curve \eqref{Partical_path} gives
        $$h(R(t;r),t)=h_0(r)\exp\left(\int_0^t\left(ur^{-1}-\partial_r u\right)(R(s;r),s)\, \mathrm{d}s\right).$$
        If $h_0(r)=0$ for all $r>r_1$, then $h=0$, which implies $\partial_r g=\left(1-\rho g^3\right)g r^{-1}$.
    \end{proof}
    Furthermore, we obtain the following result.
    \begin{lemma}
        Given $g_0(r_1)>0$, for system \eqref{Symmetric_equation}, if the initial data satisfy
        $$g_0(r)=g_0(r_1)r\left[3g_0(r_1)^3\int_{r_1}^{r}\rho_0(s) s^2 \,\mathrm{d}s+r_1^3\right]^{-\frac{1}{3}},$$
        then for all time,
        $$g(r,t)=g_0(r_1)r\left[3g_0(r_1)^3\int_{r_1}^{r}\rho(s,t) s^2 \,\mathrm{d}s+r_1^3\right]^{-\frac{1}{3}}.$$
    \end{lemma}
    \begin{proof}
        From Lemma \ref{Eu_structure_lemma}, we have
        $\partial_r g=\left(1-\rho g^3\right)g r^{-1}$,
        which can be rewritten as
        \begin{equation}
            \label{Eu_g_1}
            \partial_r\left(r^3 g^{-3}\right)=3\rho r^2.
        \end{equation}
        Integrating \eqref{Eu_g_1} with respect to the radial variable over $(r_1,r)$ yields
        \begin{equation}
            \label{Eu_g_2}
            r^3 g^{-3}(r,t)=3\int_{r_1}^{r}\rho(s,t) s^2 \,\mathrm{d}s + r_1^3 g^{-3}(r_1,t).
        \end{equation}
        At the boundary $r=r_1$, equation $\eqref{Symmetric_equation}_4$ and the boundary condition $u(r_1,t)=0$ imply $\partial_t g(r_1,t)=0$, so $g(r_1,t)=g_0(r_1)$ for all time. Substituting this into \eqref{Eu_g_2} and rearranging gives the desired identity.
    \end{proof}
    Finally, we derive the connection between \eqref{Eu_structure} and the 3D structural condition \eqref{3D_structure}.
    \begin{lemma}
        \label{Structure_source_lemma}
        Let $r=|x|$. For $r>r_1>0$, suppose that $\rho=\rho(r)$ and $\mathbf{F}=f(r) \frac{x \otimes x}{r^2}+g(r)(\mathbf{I}-\frac{x \otimes x}{r^2})$ are sufficiently smooth. If \eqref{3D_structure} holds, then \eqref{Eu_structure} holds.
    \end{lemma}
    \begin{proof}
        From $\det \mathbf{F}=fg^2$ and $\rho\det \mathbf{F}=1$, we immediately obtain $\rho fg^2=1$. Computing $\partial_l F_{ij}$ yields
        \begin{equation}
            \label{Dl_Fij}
            \begin{aligned}[b]
                \partial_l F_{ij}&=\partial_l f \frac{x_i x_j}{r^2}+\partial_l g \left(\delta_{ij}-\frac{x_ix_j}{r^2}\right)+(f-g)\partial_l\left(\frac{x_ix_j}{r^2}\right)
                \\[1mm]&=\frac{x_ix_jx_l}{r^3}\partial_r f+\left(\delta_{ij}-\frac{x_ix_j}{r^2}\right)\frac{x_l}{r}\partial_r g+\left[\frac{x_i}{r}\left(\delta_{jl}-\frac{x_jx_l}{r^2}\right)+\frac{x_j}{r}\left(\delta_{il}-\frac{x_ix_l}{r^2}\right)\right]\frac{f-g}{r}.
            \end{aligned}
        \end{equation}
        Therefore,
        \begin{equation}
            \label{Flk_DlFij}
            \begin{aligned}[b]
                F_{lk}\partial_l F_{ij}=&\,\frac{x_ix_jx_k}{r^3}f\partial_r f+\left(\delta_{ij}-\frac{x_ix_j}{r^2}\right)\frac{x_k}{r}f\partial_r g
                \\[1mm]&+\left[\frac{x_i}{r}\left(\delta_{jk}-\frac{x_jx_k}{r^2}\right)+\frac{x_j}{r}\left(\delta_{ik}-\frac{x_ix_k}{r^2}\right)\right]\frac{g(f-g)}{r}.
            \end{aligned}
        \end{equation}
        Substituting this into \eqref{3D_structure} gives
        $$\partial_r g=\left(1-\frac{g}{f}\right)\frac{g}{r}.$$
        Combining this with $\rho fg^2=1$ yields \eqref{Eu_structure}.
    \end{proof}

    \vspace{7mm}
    
    \noindent {\bf Acknowledgments:}
    The first author is supported by the Basic and Applied Basic Research Foundation of Guangdong Province (No. 2026A1515012081) and the National Natural Science Foundation of China (No. 12571233); the second author is supported by the Basic and Applied Basic Research Foundation of Guangdong Province (No. 2026A1515010740) and the National Natural Science Foundation of China (No. 12371203); the third author is supported by the National Natural Science Foundation of China (No. 12571233) and the Basic and Applied Basic Research Foundation of Guangdong Province (No. 2026A1515012081).
    
   \vspace{4mm}

\noindent {\bf Data Availability:} No datasets were generated or analysed for this study.

\vspace{2mm}

\noindent {\bf Conflicts of Interest:} The authors declare that they have no conflicts of interest.

\end{document}